\documentclass[reqno]{amsart}
\usepackage{amssymb,amsmath,amsthm,bm,mathrsfs,paralist}
\usepackage{url,xcolor,units,graphicx,mathtools}
\IfFileExists{amsrefs.sty}{\usepackage{amsrefs}}{}
\IfFileExists{bbold.sty}{\usepackage{bbold}}{}
\usepackage[T1]{fontenc}
\IfFileExists{lmodern.sty}{\usepackage{lmodern}}{}
\RequirePackage[colorlinks,citecolor=blue,urlcolor=blue]{hyperref}
\usepackage{tikz,pgfplots}
\pgfplotsset{compat=1.18}
\IfFileExists{BOONDOX-r-calo.tfm}{%
\usepackage[cal=dutchcal,calscaled=1.05,scr=boondoxo,scrscaled=1.05]{mathalfa}}{}
\renewcommand{\L}{\mathcal{L}}

\newcommand{\R}{\mathbb{R}}

\renewcommand{\d}{\mathrm{d}}
\renewcommand{\P}{\mathbf{P}}

\DeclareMathOperator{\supp}{supp}
\DeclareMathOperator{\dist}{dist}
\newcommand{\ind}{\mathbf{1}}
\newcommand{\norm}[1]{\left\lVert#1\right\rVert}
\newtheorem{proposition}{Proposition}
\newtheorem{theorem}[proposition]{Theorem}
\newtheorem{lemma}[proposition]{Lemma}
\newtheorem{corollary}[proposition]{Corollary}
\newtheorem{definition}[proposition]{Definition}

\theoremstyle{definition}
\newtheorem{remark}[proposition]{Remark}
\numberwithin{equation}{section}
\numberwithin{proposition}{section}
\title[On the ABP estimate for non-local operators]{On the Aleksandrov--Bakelman--Pucci estimate for non-local operators}
\thanks{Research supported by the Leverhulme Trust Fellowship IF-2025-040.}
\author{Mohammud Foondun}
\address{Department of Mathematics and Statistics, University of Strathclyde, Glasgow, United Kingdom}
\email{mohammud.foondun@strath.ac.uk}
\date{December 30, 2026}
\hypersetup{pdftitle={On the Aleksandrov-Bakelman-Pucci estimate for non-local operators},pdfauthor={Mohammud Foondun},linkcolor=blue}
\begin{document}
\begin{abstract}
Using an idea from Bass (1984), we show that the ABP inequality cannot hold uniformly over families of smooth
variable-order stable-like operators. Our method is probabilistic. Along the way, we also prove that the closely related Krylov estimates fail to hold uniformly over the same operators.
\end{abstract}
\maketitle
%\tableofcontents

\section{Introduction}\label{sec:intro}
Consider the second-order operator
\[
 \L u(x)=\sum_{i,j=1}^{d}a_{ij}(x)
 \frac{\partial^2u(x)}{\partial x_i\,\partial x_j},
\]
where the coefficients satisfy the uniform ellipticity condition
\[
 \lambda|\xi|^2\leq\sum_{i,j=1}^d a_{ij}(x)\xi_i\xi_j\leq\Lambda|\xi|^2
 \qquad(x,\xi\in\R^d).
\]
The celebrated Aleksandrov--Bakelman--Pucci (ABP) estimate says that for a regular subsolution $-\L u\leq f$ in a bounded set $D\subset\R^d$, we have
\begin{equation}\label{eq:localabp}
 \sup_Du\leq\sup_{\partial D}u^+
       +C(d)\frac{\operatorname{diam}(D)}{\lambda}\norm{f^+}_{L^d(D)}.
\end{equation}
The constant appearing above depends on the operator only through the ellipticity bounds and the modulus of continuity does not enter the inequality quantitatively; see for instance \cite{GT}. The estimate also underlies maximum-principle and uniqueness results for Dirichlet problems, and is a basic tool in the regularity theory for fully nonlinear elliptic equations; see, for example, \cite{Cabre2002}. If the above second-order operator is replaced by the following nonlocal operator
\begin{equation*}
 \L f(x)=\int_{\R^d}
 \bigl[f(x+h)-f(x)-\mathbf{1}_{\{|h|\le 1\}}h\cdot\nabla f(x)\bigr]n(x,h)\,\d h,
\end{equation*}
then much less is known about corresponding ABP inequalities. There are however notable exceptions. Caffarelli and Silvestre established a nonlocal ABP estimate for a fixed-order kernel class, using the concave envelope and contact set of the solution \cite{CS}. Guillén and Schwab proved a related ABP-type estimate for a restricted family of kernels with one fixed order \cite{GS}. Recently, again for fixed order kernel, \cite[Theorem 1]{WeNeedABP} gives an ABP inequality under some extra conditions. Recently Jiang and Xu \cite{JiangXu} showed that ABP-type inequality cannot hold for fixed order operators without suitable additional assumptions.  Here we will exploit the fact that the order varies.  Before stating the main result, we specify the class of operators. For symmetric kernels satisfying $n(x,h)=n(x,-h)\geq0$, the operator takes the form
\begin{equation}\label{eq:generalL}
 \L f(x)=\frac12\int_{\R^d}\bigl[f(x+h)+f(x-h)-2f(x)\bigr]n(x,h)\,\d h,
\end{equation}
where
\begin{equation}\label{eq:integrability}
 \sup_x\int_{\R^d}(1\wedge|h|^2)n(x,h)\,\d h<\infty.
\end{equation}
The kernels will be of the form,
\begin{equation}\label{eq:exactkernel}
 n(x,h)=c_{d,\rho(x)}\frac{1}{|h|^{d+\rho(x)}},
 \qquad \alpha\leq\rho(x)\leq\beta,
 \qquad 0<\alpha<\beta<2.
\end{equation}
The constant $c_{d,r}$ is positive and varies continuously as $r$ varies in $[\alpha,\beta]$. If we set $c_-:=\min_{[\alpha,\beta]}c_{d,r}$ and $c_+:=\max_{[\alpha,\beta]}c_{d,r}$, then the kernels satisfy the following bounds:
\begin{equation}\label{eq:structuralbounds}
\begin{aligned}
 c_-|h|^{-d-\alpha}&\leq n(x,h)\leq c_+|h|^{-d-\beta},&&0<|h|\leq1,\\
 c_-|h|^{-d-\beta}&\leq n(x,h)\leq c_+|h|^{-d-\alpha},&&|h|>1.
\end{aligned}
\end{equation}
For $0<r<2$, let $\L_r=-(-\Delta)^{r/2}$ denote the generator of the symmetric $r$-stable process. For $\varphi\in C_b^2(\R^d)$, its symmetric integral representation is
\begin{equation}\label{eq:stable}
 \L_r\varphi(x)=\frac{c_{d,r}}2\int_{\R^d}
 \frac{\varphi(x+h)+\varphi(x-h)-2\varphi(x)}{|h|^{d+r}}\,\d h.
\end{equation}
Throughout this paper, we will mostly use the above representation. When the stable index varies with $x$ and is given by $\rho(x)$, we write $\L_\rho\varphi(x):=\L_{\rho(x)}\varphi(x)$.
A natural nonlocal analogue of the ABP would be 
\begin{equation}\label{eq:proposedabp}
 \sup_Du\leq\sup_{D^c}u^++C\norm{f^+}_{L^p(D)},
 \qquad -\L_\rho u\leq f\quad\hbox{in }D.
\end{equation}
Here since the operator is non-local, the boundary values are dependent on the whole of $D^c$. The crucial point is that the constant $C$ would depend only on the bounds for the kernel and on $D,d,p$. In some sense, the question we address is the following: Can the constant $C$ depend only on these bounds, even when every $\rho$ is smooth? The main result of this paper is a negative answer to this question.

\begin{theorem}\label{thm:main}
Let $D$ be a ball in $\R^d$, with $d\ge1$, and fix $x_0\in D$. Let $1<\alpha<\beta<2$. There is a constant $c_*=c_*(D,x_0,d,\alpha,\beta)>0$ such that, for every $1\leq p<\infty$, $M>0$, and $\eta>0$, there are
\[
 \rho\in C^\infty(\R^d),\quad \alpha\leq\rho\leq\beta,
 \qquad 0\leq f\in C_c^\infty(D),\quad f\leq1,
\]
and a nonnegative $v\in C_b(\R^d)$ solving, in the viscosity sense,
\begin{equation}\label{eq:mainpde}
\begin{cases}
 \L_\rho v(x)=-f(x),&x\in D,\\
v=0,&x\in D^c,
\end{cases}
\end{equation}
such that
\begin{equation}\label{eq:mainconclusion}
 v(x_0)\geq c_*/2,\qquad |\supp f|<\eta,
 \qquad \norm{v}_\infty>M\norm{f}_{L^p(D)}.
\end{equation}
\end{theorem}

We will give various extensions in the next sections. But more importantly, we will show the closely related Krylov estimate fails to hold uniformly over the operators we construct. In fact we will show that for the processes associated with these operators, the expected time spent in sets of vanishing volume before exiting a fixed ball stays bounded below by a positive constant.

\subsection{Main ideas}
We adapt an idea from Bass’s one-dimensional work on local times \cite{Bass84}. Bass takes a weak limit of martingale laws and shows that the limiting process spends a positive amount of time in a set of Lebesgue measure zero. For a Krylov counterexample, it suffices to keep the expected occupation time bounded below on sets of arbitrarily small positive volume. Proposition 3.1 gives us such sets \(F\) in arbitrary dimension by arranging small, disjoint cubes inside the ball. For each \(F\), we take the \(\beta\)-stable occupation potential \(u_F\) and apply the discontinuous generator of order \(\alpha\) on \(F\) and order \(\beta\) elsewhere. This gives a conditional occupation bound for the discontinuous operator. When \(1<\alpha<\beta<2\), we smooth the order to obtain a well-posed martingale problem and use the thin-slab estimate to control the time spent in the transition region, preserving the occupation bound.

\subsection{Organization of the paper}
Section~\ref{sec:prelim} introduces the martingale problem, states the structural Krylov estimate, proves the two estimates for the reference Poisson solution, and establishes the killed martingale identity for Feller processes. Section~\ref{sec:sets} constructs the sets. Section~\ref{sec:sharp} gives the conditional occupation result for discontinuous orders and its analytic counterpart. Section~\ref{sec:smooth} proves the occupation counterexample for smooth orders. Section~\ref{sec:mainproof} proves Theorem~\ref{thm:main} and gives the deterministic full-range norm counterexample.

\subsection{Use of AI tools} AI tools were used to assist with computations and with the Lean 4 formalisation of parts of the paper. The author has checked all AI-assisted material and takes full responsibility for the content of the paper.

\subsection{Acknowledgment} A version of this problem was suggested to the author by R. Bass when the author was still a student.

\section{Preliminary results}\label{sec:prelim}

\subsection{The martingale problem and Krylov estimates}
We will associate a process to an operator via the martingale problem which we define next. On the space of c\`adl\`ag paths $D([0,\infty),\R^d)$, let $X_t(\omega)=\omega(t)$.
Inspired by \cite[Section 3]{BassJumps}, we use the following definition.

\begin{definition}\label{def:mp}
We say that a probability measure
$\P^x$ on this space solves the martingale problem for $\L$ starting at $x$
if $\P^x(X_0=x)=1$ and, with respect to the usual augmentation of the
canonical filtration, for every $\varphi\in C_c^\infty(\R^d)$,
\begin{equation}\label{eq:martingale}
 M_t^\varphi=\varphi(X_t)-\varphi(X_0)-\int_0^t\L\varphi(X_s)\,\d s
\end{equation}
is a martingale.
\end{definition}

Let
\[
 \tau_D=\inf\{t>0:X_t\notin D\}.
\]
A Krylov estimate is an inequality of the following type,
\begin{equation}\label{eq:krylov}
 \sup_{x\in D}\mathbb{E}^x\int_0^{\tau_D}|f(X_s)|\,\d s
       \leq C\norm{f}_{L^p(D)},
\end{equation}
where $C$ is independent of the coefficients appearing in the operator associated with the process $X$. Taking $f=\ind_E$ would force
\[
 \sup_{x\in D}\mathbb{E}^x\int_0^{\tau_D}\ind_E(X_s)\,\d s\leq C|E|^{1/p}.
\]

To contradict the Krylov estimate, it therefore suffices to show that the left hand side of the above display is bounded below by a positive constant no matter how small the set $E$ is. The corresponding PDE estimate with zero exterior data is
\begin{equation}\label{eq:normabp}
 \norm{u}_{L^\infty(D)}\leq C\norm{f}_{L^p(D)},\qquad -\L u=f\ \hbox{in }D,
 \quad u=0\ \hbox{on }D^c.
\end{equation}
The occupation potential for the Dirichlet problem is
\[
 v(x)=\mathbb E^x\int_0^{\tau_D}f(X_s)\,\d s,\qquad x\in D,
 \qquad v=0\quad\text{on }D^c,
\]
where $X$ is the coordinate process under a solution $\P^x$ of the
martingale problem for $\L$ defined above.
Section~\ref{sec:mainproof} proves that $v$ is a viscosity solution for
the smooth variable orders used in the construction.

\subsection{The Poisson problem}\label{subsec:reference-poisson}

We first provide some information about $F$ which we will construct in Section~\ref{sec:sets}. Fix $0<\alpha<\beta<2$ and write
$\delta=\beta-\alpha$. Given $D$ and the point $x_0\in D$,  we choose a point $z_Q\in D\setminus\{x_0\}$
and a side length $\ell_Q>0$ with
\[
 \frac{\sqrt d\,\ell_Q}{2}<\dist(z_Q,D^c\cup\{x_0\}).
\]
Set
\[
 Q=z_Q+[-\ell_Q/2,\ell_Q/2]^d\Subset D\setminus\{x_0\}.
\]
This is the fixed closed cube in which we place $F$ which will consist of a finite disjoint collection of cubes and the support of the source $f_F$ defined below. It is a closed interval when $d=1$.
Let $Q^\circ$ denote its interior. For sets $A,B$, we write
$A\Subset B$ when $\overline A$ is compact and contained in the
interior of $B$. In particular, $F\Subset Q$ means
$\overline F\subset Q^\circ$ with positive distance from $\partial Q$.

For a set $F\subset Q$, define the variable order and its generator by
\begin{equation}\label{eq:sharporder}
 \rho_F(x)=\begin{cases}\alpha,&x\in F,\\\beta,&x\notin F,\end{cases}
 \qquad \L_F\varphi(x)=\L_{\rho_F(x)}\varphi(x).
\end{equation}

For a finite union of pairwise disjoint closed cubes $F$, write
$\mathcal C(F)$ for its family of component cubes.

\begin{lemma}\label{lem:referencepotential}
There is a constant $c_1>0$ such that for every finite union $F\Subset Q$
of pairwise disjoint closed cubes one can choose
\begin{equation}\label{eq:source}
 f_F\in C_c^\infty(F^\circ),\qquad 0\le f_F\le1,\qquad
 \int_F f_F(y)\,\d y\ge c_1|F|.
\end{equation}
Here $F^\circ$ denotes the interior of $F$, and $c_1$ is independent of
the number and sizes of its cubes.
\end{lemma}
\begin{proof}
We first construct $f_F$. Fix $\eta\in C_c^\infty((-1/2,1/2)^d)$ with $0\leq\eta\leq1$ and
$a_\eta:=\int_{\mathbb R^d}\eta(z)\,\d z>0$. For each $C\in\mathcal C(F)$,
write $z_C$ for its centre and $r_C$ for its side length, and set
\[
 \eta_C(y)=\eta\!\left(\frac{y-z_C}{r_C}\right),
 \qquad f_F(y)=\sum_{C\in\mathcal C(F)}\eta_C(y).
\]
Each $\eta_C$ is supported strictly inside $C$. The cubes are pairwise
disjoint, so the supports of these functions are disjoint. Consequently
$f_F\in C_c^\infty(F^\circ)$ and $0\leq f_F\leq1$. A change of variables
gives
\[
 \int_C\eta_C(y)\,\d y
 =r_C^d\int_{\mathbb R^d}\eta(z)\,\d z
 =a_\eta|C|.
\]
Summing over the cubes yields $\int_F f_F(y)\,\d y=a_\eta|F|$, so we may
take $c_1=a_\eta$.
\end{proof}

Define $u_F$ by the fixed-order Dirichlet problem
\begin{equation}\label{eq:reference}
 -\L_\beta u_F=f_F\quad\hbox{in }D,\qquad u_F=0\quad\hbox{on }D^c.
\end{equation}
Proposition~\ref{prop:reference-poisson} below deals with existence and uniqueness issues.
The function $f_F$ is supported in $F$ which is a subset of $D$. We therefore have 
\begin{equation}\label{eq:sharpdefect}
 -\L_Fu_F=0\quad\hbox{on }D\setminus F,\qquad
 -\L_Fu_F=-\L_\alpha u_F\quad\hbox{on }F.
\end{equation}

\subsection{Estimates for the Poisson problem}

Let $\Gamma_\beta$ be the fundamental solution of $-\L_\beta=(-\Delta)^{\beta/2}$ on the whole space, 
so that $-\L_\beta\Gamma_\beta=\delta_0$ holds in the sense of distributions.
By \cite[Definition 1.7 and Theorem 2.3]{Bucur}, we may take
\begin{equation}\label{eq:fundamental-beta}
 \Gamma_\beta(z)=
 \begin{cases}
 b_{d,\beta}|z|^{\beta-d},&\beta<d,\\
 b_1\log(1/|z|),&d=\beta=1,\\
 -b_\beta|z|^{\beta-1},&d=1,\quad 1<\beta<2,
 \end{cases}
 \qquad z\ne0,
\end{equation}
where $b_{d,\beta}$, $b_1$, and $b_\beta$ are positive constants. We set 
\begin{equation}\label{eq:Phi}
 \Phi_{d,\delta}(z)=\begin{cases}
 1+|z|^{-d+\delta},&0<\delta<d,\\
 1+\log^+(1/|z|),&\delta=d,\\
 1,&\delta>d.
 \end{cases}
\end{equation}
Since $\delta=\beta-\alpha\in(0,2)$, the last two cases can occur only
in dimension one.  Choose $\chi\in C_c^\infty(D)$ with $0\le\chi\le1$ and $\chi=1$ on a
neighbourhood of $\overline Q$. Fix $0<a<1/4$ small enough that
$\chi(z)=1$ whenever $\dist(z,Q)\le 2a$. For $y\in Q$, define
\[
 K_y(z)=\chi(z)\Gamma_\beta(z-y),\qquad z\ne y.
\]
The following lemma treats $\beta\ge d$.
Since $\beta<2$, this means $d=1$ and $1\le\beta<2$. $D$ will therefore be a 
bounded interval in this case.

\begin{lemma}\label{lem:localizedRecurrent}
For distinct $x,y\in Q$,
\[
 \int_{\R}\frac{|K_y(x+h)+K_y(x-h)-2K_y(x)|}{|h|^{1+\alpha}}\,\d h
 \le C \Phi_{1,\delta}(x-y).
\]
\end{lemma}
\begin{proof}
We set $w=x-y$, $r=|w|$, and $L=\operatorname{diam}(D)$ and put 
\[
 I=\int_\R\frac{|K_y(x+h)+K_y(x-h)-2K_y(x)|}{|h|^{1+\alpha}}\,\d h .
\]
We first suppose $r\ge a/4$ and split the integral as follows $I=I_1+I_2$, where
\begin{align*}
 I_1&=\int_{|h|\le a/8}\frac{|K_y(x+h)+K_y(x-h)-2K_y(x)|}{|h|^{1+\alpha}}\,\d h,\\
 I_2&=\int_{|h|>a/8}\frac{|K_y(x+h)+K_y(x-h)-2K_y(x)|}{|h|^{1+\alpha}}\,\d h.
\end{align*}
In the region of integration of $I_1$, $\chi=1$.
Differentiating \eqref{eq:fundamental-beta} twice gives, for $u\ne0$,
\[
 \Gamma_1''(u)=b_1|u|^{-2},\qquad
 \Gamma_\beta''(u)=b_\beta(\beta-1)(2-\beta)|u|^{\beta-3}
 \quad(1<\beta<2).
\]
Hence, for $|u|\ge a/8$,
\[
 |\Gamma_\beta''(u)|\le
 \begin{cases}
 b_1(8/a)^2,&\beta=1,\\
 b_\beta(\beta-1)(2-\beta)(8/a)^{3-\beta},&1<\beta<2.
 \end{cases}
\]
Taylor's formula together with these bounds give
\begin{align*}
 |K_y(x+h)+K_y(x-h)-2K_y(x)|
 &\le\int_{-|h|}^{|h|}(|h|-|t|)|\Gamma_\beta''(x+t-y)|\,\d t\\
 &\le C\int_{-|h|}^{|h|}(|h|-|t|)\,\d t=C|h|^2 .
\end{align*}
We therefore have
\[
 I_1\le 2C\int_0^{a/8}h^{1-\alpha}\,\d h
    =\frac{2C}{2-\alpha}(a/8)^{2-\alpha}.
\]
We now bound $I_2$. We use $0\le\chi\le1$ and the fact that $\chi$ vanishes outside
$D$ to obtain
\[
 \|K_y\|_1\le\int_{-L}^L|\Gamma_\beta(u)|\,\d u
 =\begin{cases}
 2b_1\displaystyle\int_0^L|\log u|\,\d u,&\beta=1,\\
 2b_\beta L^\beta/\beta,&1<\beta<2.
 \end{cases}
\]
$\|K_y\|_1$ is therefore finite. Also
\[
 |K_y(x)|\le \sup_{a/4\le |u|\le L}|\Gamma_\beta(u)|<\infty .
\]
Using the triangle inequality, we obtain
\begin{align*}
 I_2
 &\le (8/a)^{1+\alpha}
       \int_{\R}\bigl(|K_y(x+h)|+|K_y(x-h)|\bigr)\,\d h\\
 &\quad+4|K_y(x)|\int_{a/8}^\infty h^{-1-\alpha}\,\d h\\
 &=2(8/a)^{1+\alpha}\|K_y\|_1
   +\frac{4}{\alpha}(8/a)^\alpha|K_y(x)|
 \le C.
\end{align*}
It follows that $I\le C$ when $r\ge a/4$.  We now suppose $0<r<a/4$ and split the integral into three terms as follows,
\begin{align*}
 I
 &=\int_{|h|<r/2}\frac{|K_y(x+h)+K_y(x-h)-2K_y(x)|}{|h|^{1+\alpha}}\,\d h\\
 &\quad+\int_{r/2\le |h|<a}\frac{|K_y(x+h)+K_y(x-h)-2K_y(x)|}{|h|^{1+\alpha}}\,\d h\\
 &\quad+\int_{|h|\ge a}\frac{|K_y(x+h)+K_y(x-h)-2K_y(x)|}{|h|^{1+\alpha}}\,\d h .
\end{align*}
We first consider the case $\beta=1$. On $|h|<r/2$, we use 
$\Gamma_1''(u)=b_1/u^2$ and Taylor's formula to obtain 
\[
 |K_y(x+h)+K_y(x-h)-2K_y(x)|
 \le \int_{-|h|}^{|h|}(|h|-|t|)\frac{b_1}{|w+t|^2}\,\d t
 \le 4b_1r^{-2}|h|^2.
\]
Therefore
\begin{align*}
 \int_{|h|<r/2}\frac{|K_y(x+h)+K_y(x-h)-2K_y(x)|}{|h|^{1+\alpha}}\,\d h
 &\le 8b_1 r^{-2}\int_0^{r/2} h^{1-\alpha}\,\d h\\
 &=\frac{8b_1 r^{-2}}{2-\alpha}(r/2)^{2-\alpha}
 \le Cr^{-\alpha}.
\end{align*}
For $r/2\le |h|<a$ and $h\ne\pm w$, we have
\[
 K_y(x+h)+K_y(x-h)-2K_y(x)=-b_1\log\frac{|w+h|\,|w-h|}{r^2}
                 =-b_1\log|1-(h/r)^2|.
\]
Substituting $t=|h|/r$ gives
\begin{align*}
 &\int_{r/2\le |h|<a}\frac{|K_y(x+h)+K_y(x-h)-2K_y(x)|}{|h|^{1+\alpha}}\,\d h\\
 &\quad=2b_1r^{-\alpha}\int_{1/2}^{a/r}
      \frac{|\log|1-t^2||}{t^{1+\alpha}}\,\d t\\
 &\quad\le Cr^{-\alpha}\left(
       \int_{1/2}^2 (|\log|1-t||+\log 3)\,\d t
       +\int_2^\infty \frac{\log t}{t^{1+\alpha}}\,\d t\right)\\
 &\quad\le Cr^{-\alpha}.
\end{align*}

For $|h|\ge a$, we have $|w\pm h|\ge a-r>3a/4$. When
$\chi(x\pm h)\ne0$, we also have $|w\pm h|\le L$, so
$K_y(x\pm h)$ are uniformly bounded. Since
$|K_y(x)|=b_1\log(1/r)$, we obtain
\begin{align*}
 &\int_{|h|\ge a}\frac{|K_y(x+h)+K_y(x-h)-2K_y(x)|}{|h|^{1+\alpha}}\,\d h\\
 &\quad\le C(1+\log(1/r))\int_{|h|\ge a}|h|^{-1-\alpha}\,\d h\\
 &\quad=\frac{2C a^{-\alpha}}{\alpha}(1+\log(1/r))
 \le C(1+r^{-\alpha}).
\end{align*}
The last inequality uses $\log(1/r)\le r^{-\alpha}/\alpha$ for
$0<r<1$. Combining these inequalities, we obtain
\[
 I\le C\bigl(r^{-\alpha}+r^{-\alpha}+1+r^{-\alpha}\bigr)
 \le C'(1+r^{\delta-1}),
\]
where $\delta=1-\alpha<1$.  We next consider the case $1<\beta<2$.  For $|h|<r/2$, we have $|w+t|\ge r/2$ whenever $|t|\le |h|$.
Using $\Gamma_\beta''(u)=b_\beta(\beta-1)(2-\beta)|u|^{\beta-3}$,
we obtain
\begin{align*}
 |K_y(x+h)+K_y(x-h)-2K_y(x)|
 &\le b_\beta(\beta-1)(2-\beta)
      \int_{-|h|}^{|h|}(|h|-|t|)|w+t|^{\beta-3}\,\d t\\
 &\le b_\beta(\beta-1)(2-\beta)(r/2)^{\beta-3}|h|^2.
\end{align*}
Therefore
\begin{align*}
 \int_{|h|<r/2}\frac{|K_y(x+h)+K_y(x-h)-2K_y(x)|}{|h|^{1+\alpha}}\,\d h
 &\le 2Cr^{\beta-3}\int_0^{r/2} h^{1-\alpha}\,\d h\\
 &=\frac{2Cr^{\beta-3}}{2-\alpha}(r/2)^{2-\alpha}
 \le Cr^{\delta-1}.
\end{align*}
On $r/2\le |h|<a$, the triangle inequality gives
\[
 |K_y(x+h)+K_y(x-h)-2K_y(x)|
 \le b_\beta\bigl(2(3|h|)^{\beta-1}+2(2|h|)^{\beta-1}\bigr)
 \le C|h|^{\beta-1}.
\]
Therefore
\[
 \int_{r/2\le |h|<a}\frac{|K_y(x+h)+K_y(x-h)-2K_y(x)|}{|h|^{1+\alpha}}\,\d h
 \le 2C\int_{r/2}^a h^{\delta-2}\,\d h.
\]
Evaluating the integral in the last display gives
\[
 \int_{r/2}^a h^{\delta-2}\,\d h
 =\begin{cases}
 \dfrac{(r/2)^{\delta-1}-a^{\delta-1}}{1-\delta}
 \le \dfrac{(r/2)^{\delta-1}}{1-\delta},&\delta<1,\\[6pt]
 \log(2a/r)\le\log(1/r),&\delta=1,\\[3pt]
 \dfrac{a^{\delta-1}-(r/2)^{\delta-1}}{\delta-1}
 \le \dfrac{a^{\delta-1}}{\delta-1},&\delta>1 .
 \end{cases}
\]
Finally, $\|K_y\|_\infty\le b_\beta L^{\beta-1}$ since
$|z-y|\le L$ wherever $\chi(z)\ne0$. Hence
\begin{align*}
 &\int_{|h|\ge a}\frac{|K_y(x+h)+K_y(x-h)-2K_y(x)|}{|h|^{1+\alpha}}\,\d h\\
 &\quad\le 8\|K_y\|_\infty\int_a^\infty h^{-1-\alpha}\,\d h\\
 &\quad=\frac{8a^{-\alpha}}{\alpha}\|K_y\|_\infty\\
 &\quad\le C.
\end{align*}
Combining the bounds for the three integrals gives
\[
 I\le C\begin{cases}
 r^{\delta-1}+r^{\delta-1}+1,&\delta<1,\\
 1+\log(1/r)+1,&\delta=1,\\
 r^{\delta-1}+1+1,&\delta>1.
 \end{cases}
\]
Since $0<r<a/4<1$, we have $r^{\delta-1}\le1$ when $\delta>1$
and $\log(1/r)=\log^+(1/r)$. The displayed bound therefore proves
the three estimates for $0<r<a/4$. Together with the bound
for $r\ge a/4$, this proves the lemma.
\end{proof}

We now assume $\beta<d$.

\begin{lemma}\label{lem:localizedPower}
For distinct $x,y\in Q$,
\[
 \int_{\R^d}\frac{|K_y(x+h)+K_y(x-h)-2K_y(x)|}{|h|^{d+\alpha}}\,\d h
 \le C\Phi_{d,\delta}(x-y)
 \]
where $C$ is independent of $x,y$.
\end{lemma}
\begin{proof}
First consider the kernel without the cutoff,
\[
 \widetilde K_y(z)=\Gamma_\beta(z-y)=b_{d,\beta}|z-y|^{\beta-d},
 \qquad z\ne y .
\]
For $x\ne y$, put $r=|x-y|$, $e=(x-y)/r$, and $\gamma=\beta-d<0$.
The change of variables $h=rk$ gives
\begin{align*}
 &\int_{\R^d}\frac{|\widetilde K_y(x+h)+\widetilde K_y(x-h)-2\widetilde K_y(x)|}{|h|^{d+\alpha}}\,\d h\\
 &\quad= b_{d,\beta}r^{\delta-d}
    \int_{\R^d}\frac{\bigl||e+k|^\gamma+|e-k|^\gamma-2\bigr|}{|k|^{d+\alpha}}\,\d k .
\end{align*}
We now split the integral appearing in the display above,
\begin{align*}
 &\int_{\R^d}\frac{\bigl||e+k|^\gamma+|e-k|^\gamma-2\bigr|}{|k|^{d+\alpha}}\,\d k\\
 &\quad=\int_{|k|<1/2}\frac{\bigl||e+k|^\gamma+|e-k|^\gamma-2\bigr|}
                               {|k|^{d+\alpha}}\,\d k\\
 &\qquad+\int_{1/2\le |k|\le2}\frac{\bigl||e+k|^\gamma+|e-k|^\gamma-2\bigr|}
                                     {|k|^{d+\alpha}}\,\d k\\
 &\qquad+\int_{|k|>2}\frac{\bigl||e+k|^\gamma+|e-k|^\gamma-2\bigr|}
                               {|k|^{d+\alpha}}\,\d k .
\end{align*}
For $z\ne0$,
\[
 D^2(|\cdot|^\gamma)(z)=\gamma|z|^{\gamma-2}I+\gamma(\gamma-2)|z|^{\gamma-4}zz^\top .
\]
If $|k|<1/2$, then $1/2\le|e+tk|\le3/2$ for $|t|\le1$.
Taylor's formula with integral remainder gives
\begin{align*}
 \bigl||e+k|^\gamma+|e-k|^\gamma-2\bigr|
 &\le \int_{-1}^1(1-|t|)
      \bigl|k^\top D^2(|\cdot|^\gamma)(e+tk)k\bigr|\,\d t\\
 &\le C|k|^2.
\end{align*}
Consequently,
\[
 \int_{|k|<1/2}\frac{\bigl||e+k|^\gamma+|e-k|^\gamma-2\bigr|}
                       {|k|^{d+\alpha}}\,\d k
 \le C\int_0^{1/2}t^{1-\alpha}\,\d t
 = C\,\frac{2^{\alpha-2}}{2-\alpha}.
\]
On $1/2\le |k|\le2$, $|k|^{-d-\alpha}\le 2^{d+\alpha}$.
Changing variables to $z=e+k$ and $z=e-k$ in the two singular
terms gives
\begin{align*}
 &\int_{1/2\le |k|\le2}\frac{\bigl||e+k|^\gamma+|e-k|^\gamma-2\bigr|}
                              {|k|^{d+\alpha}}\,\d k\\
 &\quad\le 2^{d+\alpha}\left(2|B(0,2)|+2\int_{|z|\le3}|z|^{\beta-d}\,\d z\right)\\
 &\quad=2^{d+\alpha}\left(2|B(0,2)|+
                  2|\mathbb S^{d-1}|\frac{3^\beta}{\beta}\right).
\end{align*}
If $|k|>2$, then $|e\pm k|\ge |k|-1>1$ and $\gamma<0$, so the numerator
is bounded by $2$. Therefore
\[
 \int_{|k|>2}\frac{\bigl||e+k|^\gamma+|e-k|^\gamma-2\bigr|}
                     {|k|^{d+\alpha}}\,\d k
 \le 2|\mathbb S^{d-1}|\int_2^\infty t^{-1-\alpha}\,\d t
 =\frac{2|\mathbb S^{d-1}|}{\alpha}\,2^{-\alpha}.
\]
The three bounds are uniform in the unit vector $e$. We therefore have
\[ \int_{\R^d}\frac{|\widetilde K_y(x+h)+\widetilde K_y(x-h)-2\widetilde K_y(x)|}{|h|^{d+\alpha}}\,\d h \le Cr^{\delta-d}.\]

To restore the cutoff, write $K_y=\widetilde K_y-R_y$, where
$R_y(z)=(1-\chi(z))\widetilde K_y(z)$ is extended by zero at $z=y$.
Wherever $1-\chi(z)\ne0$, we have $|z-y|\ge2a$. Hence
\[
 \|R_y\|_\infty\le b_{d,\beta}(2a)^{\beta-d}
 \qquad\text{uniformly for }y\in Q .
\]
For $x\in Q$ and $|h|<a$, $R_y$ vanishes at $x$ and $x\pm h$.
Consequently,
\begin{align*}
 &\int_{\R^d}\frac{|R_y(x+h)+R_y(x-h)-2R_y(x)|}{|h|^{d+\alpha}}\,\d h\\
 &\quad=\int_{|h|\ge a}\frac{|R_y(x+h)+R_y(x-h)-2R_y(x)|}{|h|^{d+\alpha}}\,\d h\\
 &\quad\le 2\|R_y\|_\infty|\mathbb S^{d-1}|\int_a^\infty t^{-1-\alpha}\,\d t
 \le C.
\end{align*}
The triangle inequality proves the claim, since
$\Phi_{d,\delta}(x-y)=1+r^{\delta-d}$ when $\beta<d$.
\end{proof}

Let $f\in C_c^\infty(Q^\circ)$, and let $u\in C_b(\R^d)\cap C^\infty(D)$
solve $-\L_\beta u=f$ in $D$ with $u=0$ on $D^c$. Choose
$0\le\chi\le1$ in $C_c^\infty(D)$ with $\chi=1$ on a neighbourhood of
$Q$. Set
\begin{equation}\label{eq:localize-poisson}
 V=\Gamma_\beta*f,\qquad w=\chi V,\qquad b=(1-\chi)V,\qquad H=u-w .
\end{equation}
To bound the growth of $\Gamma_\beta$ at infinity in the next two proofs, set
\[
 \theta=\begin{cases}
 0,&\beta<d,\\
 1/2,&d=\beta=1,\\
 \beta-1,&d=1,\quad 1<\beta<2 .
 \end{cases}
\]
Then $\theta<\beta$ and $|\Gamma_\beta(z)|\le C(1+|z|^\theta)$ for $|z|\ge1$.

\begin{proposition}\label{prop:localize-poisson}
The correction $H$ satisfies
\begin{equation}\label{eq:poisson-correction}
 -\L_\beta H=-\L_\beta b\quad\text{in }D,\qquad H=0\quad\text{on }D^c.
\end{equation}
For every $x\in Q$, we have
\begin{equation}\label{eq:poisson-correction-tail}
 (-\L_\beta)b(x)
 =-c_{d,\beta}\int_{\R^d}\frac{b(y)}{|x-y|^{d+\beta}}\,\d y.
\end{equation}
\end{proposition}

\begin{proof}
From the fundamental solution $-\L_\beta V=f$ in the sense
of distributions. Moreover, for every multi-index $\nu$,
\[
 \partial^\nu V(x)=\int_{\R^d}\Gamma_\beta(z)\,\partial^\nu f(x-z)\,\d z,
\]
which gives smoothness and bounds on compact sets for every derivative, and
the bound on $\Gamma_\beta$ gives $|V(x)|\le C_f(1+|x|^\theta)$. Fix a
compact set $E\subset\R^d$ and set $E_1=\{z:\dist(z,E)\le1\}$. We therefore have 
\begin{align*}
 &\int_{\R^d}\frac{|V(x+h)+V(x-h)-2V(x)|}{|h|^{d+\beta}}\,\d h\\
 &\quad=\int_{|h|\le1}\frac{|V(x+h)+V(x-h)-2V(x)|}{|h|^{d+\beta}}\,\d h\\
 &\quad\phantom{=}\,+\int_{|h|>1}\frac{|V(x+h)+V(x-h)-2V(x)|}{|h|^{d+\beta}}\,\d h\\
 &\quad\le |\mathbb S^{d-1}|\|D^2 V\|_{L^\infty(E_1)}
               \int_0^1 r^{1-\beta}\,\d r
       +C_{E,f}\int_1^\infty(1+r^\theta)r^{-1-\beta}\,\d r .
\end{align*}

The radial integrals equal $(2-\beta)^{-1}$ and
$\beta^{-1}+(\beta-\theta)^{-1}$, respectively. These bounds also
give an integrable majorant uniform in $x\in E$, so the jump formula
is continuous. The distributional identity then gives
$-\L_\beta V=f$ pointwise.

Since $V=w+b$, we have $-\L_\beta w=f-(-\L_\beta)b$. This and $-\L_\beta u=f$ gives the equation in \eqref{eq:poisson-correction}. Both $u$ and $w$ vanish
on $D^c$, so $H$ has zero exterior data.

Since $b$ vanishes in a neighbourhood of $Q$, choose $0<a<1$
so that $b(x)=b(x+h)=b(x-h)=0$ for $x\in Q$ and $|h|<a$.
The symmetric jump formula gives
\[
 (-\L_\beta)b(x)=-\frac{c_{d,\beta}}2
 \int_{|h|\ge a}\frac{b(x+h)+b(x-h)-2b(x)}{|h|^{d+\beta}}\,\d h .
\]
The growth bound on $b$ gives
\[
 \int_{|h|\ge a}\frac{|b(x+h)|+|b(x-h)|}{|h|^{d+\beta}}\,\d h
 \le C\left(\int_a^1 r^{-1-\beta}\,\d r
        +\int_1^\infty(1+r^\theta)r^{-1-\beta}\,\d r\right)<\infty.
\]
Since $b(x)=0$, changing $h$ to $-h$ in the term with $b(x-h)$
makes the two contributions equal. Substituting $y=x+h$ then gives
\begin{align*}
 (-\L_\beta)b(x)
 &=-c_{d,\beta}\int_{|h|\ge a}\frac{b(x+h)}{|h|^{d+\beta}}\,\d h\\
 &=-c_{d,\beta}\int_{\R^d}\frac{b(y)}{|x-y|^{d+\beta}}\,\d y ,
\end{align*}
where the last step uses $b(y)=0$ for $|x-y|<a$.
\end{proof}

\begin{proposition}\label{prop:cutoff-forcing}
Under the assumptions preceding Proposition~\ref{prop:localize-poisson}, suppose
$f\ge0$ and set $M=\int_Q f(y)\,\d y$. Then $(-\L_\beta)b$ is smooth
on a neighbourhood of $\overline D$. For every integer $k\ge0$,
\begin{equation}\label{eq:cutoff-forcing}
 \|(-\L_\beta)b\|_{C^k(\overline D)}\le C_k M ,
\end{equation}
where $C_k$ depends only on $d,\beta,D,Q,\chi$ and $k$.
\end{proposition}

\begin{proof}
We begin with 
\[
 b(x)=\int_Q (1-\chi(x))\Gamma_\beta(x-y)f(y)\,\d y.
\]
The factor $1-\chi$ vanishes identically on a fixed neighbourhood of
$Q$. Wherever this factor or any of its derivatives can be nonzero,
$|x-y|$ is bounded from below uniformly for $y\in Q$. This justifies
differentiation under the integral in $x$ at every order. On each fixed
bounded set $E$ this gives, for every multi-index $\nu$,
\[
 \sup_{x\in E}|\partial^\nu b(x)|
 \le M\sup_{\substack{x\in E\\y\in Q}}
 \bigl|\partial_x^\nu\big((1-\chi(x))\Gamma_\beta(x-y)\big)\bigr|
 \le C_{\nu,E}M,
\]
where the product is extended by zero near $Q$.
For $|x|$ sufficiently large, $\chi(x)=0$ and
$1\le |x-y|\le2|x|$ for $y\in Q$. Differentiating
\eqref{eq:fundamental-beta} away from the origin shows that the
derivatives have at most the same growth as the kernel. Hence with
the same exponent $\theta$,
\[
 |\partial^\nu b(x)|\le C_\nu M(1+|x|^\theta).
\]
Let $x$ range over a fixed bounded neighbourhood of $\overline D$.
For $|h|\le1$, the Taylor remainder gives
\[
 |\partial^\nu b(x+h)+\partial^\nu b(x-h)-2\partial^\nu b(x)|
 \le |h|^2\sup_{|t|\le1}\|D^2\partial^\nu b(x+th)\|
 \le C_\nu M|h|^2.
\]
For $|h|>1$,
\begin{align*}
 &|\partial^\nu b(x+h)+\partial^\nu b(x-h)-2\partial^\nu b(x)|\\
 &\quad\le |\partial^\nu b(x+h)|+|\partial^\nu b(x-h)|+2|\partial^\nu b(x)|\\
 &\quad\le C_\nu M(1+|h|^\theta).
\end{align*}
 Differentiating under the integral gives
\[
 \partial^\nu((-\L_\beta)b)(x)
 =-\frac{c_{d,\beta}}2\int_{\R^d}
   \frac{\partial^\nu b(x+h)+\partial^\nu b(x-h)-2\partial^\nu b(x)}{|h|^{d+\beta}}\,\d h .
\]
The bounds on the second differences give
\begin{align*}
 |\partial^\nu((-\L_\beta)b)(x)|
 &\le C_\nu M\left(\int_0^1 r^{1-\beta}\,\d r
            +\int_1^\infty(1+r^\theta)r^{-1-\beta}\,\d r\right)\\
 &= C_\nu M\left(\frac1{2-\beta}+\frac1\beta+\frac1{\beta-\theta}\right)
 \le C_\nu' M .
\end{align*}
The same majorants give continuity of the derivatives by dominated
convergence. Taking all $|\nu|\le k$ proves \eqref{eq:cutoff-forcing}.
\end{proof}

For the rest of this section we assume that $f\ge0$ and $0<\alpha<\beta<2$.
Fix $0<r_1<\tfrac12\dist(Q,D^c)$ and set
\[
 Q_1=\{z\in\R^d:\dist(z,Q)<r_1\}.
\]
Then $Q\Subset Q_1\Subset D$. Choose the cutoff $\chi$ in
\eqref{eq:localize-poisson} to equal one on a neighbourhood of
$\overline{Q_1}$. Recall that  $M=\int_Q f(y)\,\d y$.

\begin{lemma}\label{lem:correction-second-difference}
There is a constant $C$, depending only on $d,\alpha,\beta,D,Q,r_1$
and $\chi$, such that
\[
 \sup_{x\in Q}\int_{\R^d}
 \frac{|H(x+h)+H(x-h)-2H(x)|}{|h|^{d+\alpha}}\,\d h\leq CM.
\]
\end{lemma}
\begin{proof}
Set \(g=(-\mathcal L_\beta)b\). Propositions 2.5 and 2.6 give
\[
(-\mathcal L_\beta)H=g\quad\text{in }D,\qquad
H=0\quad\text{on }D^c,\qquad
\|g\|_{C^2(\overline D)}\le CM.
\]
Comparison with the solution for constant forcing on the ball gives the global Dirichlet bound of Ros-Oton and Serra \cite[Claim 2.8]{RSDirichlet} with \(s=\beta/2\). Thus
\[
\|H\|_{L^\infty(\mathbb R^d)}
\le C\,\operatorname{diam}(D)^\beta\|g\|_{L^\infty(D)}
\le CM.
\]
The comparison applies directly to \(H\), which is a continuous pointwise solution with zero exterior data. 

Set \(r_2=\tfrac12\operatorname{dist}(Q_1,D^c)\). For each \(z\in Q_1\), apply the interior Schauder estimate \cite[Theorem 1.10.13]{FRROBook} on \(B(z,r_2)\) with forcing exponent \(\sigma=2-\beta/2\). Since \(\sigma<2\), the \(C^2\) bound on \(g\) controls its \(C^\sigma\) norm. The estimate gains \(\beta\) derivatives, giving exponent \(\sigma+\beta=2+\beta/2>2\). The weighted tail of \(H\) in the estimate is bounded by \(C\|H\|_{L^\infty(\mathbb R^d)}\). Since \(r_2\) is fixed, the estimate at the centre \(z\) is uniform over \(Q_1\), and hence
\[
\|D^2H\|_{L^\infty(Q_1)}
\le C\bigl(\|H\|_{L^\infty(\mathbb R^d)}
             +\|g\|_{C^2(\overline D)}\bigr)
\le CM.
\]

Now fix \(x\in Q\) and let \(a=r_1/2\). For \(|h|<a\), the segment from \(x-h\) to \(x+h\) lies in \(Q_1\). Taylor’s formula along this segment gives
\[
|H(x+h)+H(x-h)-2H(x)|
\le |h|^2\|D^2H\|_{L^\infty(Q_1)}
\le CM|h|^2.
\]
For \(|h|\ge a\), the same numerator in absolute value is bounded by \(4\|H\|_{L^\infty(\mathbb R^d)}\le CM\). Splitting the integral at \(a\) and using polar coordinates gives
\[
\begin{aligned}
&\int_{\mathbb R^d}
\frac{|H(x+h)+H(x-h)-2H(x)|}{|h|^{d+\alpha}}\,dh\\
&\quad\le CM\left(
\int_{|h|<a}|h|^{2-d-\alpha}\,dh
+\int_{|h|\ge a}|h|^{-d-\alpha}\,dh
\right)\\
&\quad\le CM\left(
\frac{a^{2-\alpha}}{2-\alpha}
+\frac{a^{-\alpha}}{\alpha}
\right).
\end{aligned}
\]
The right-hand side is uniform in \(x\in Q\), which proves the lemma.
\end{proof}

Let $G_D^{(\beta)}(x,y)$ be the Green function of the symmetric
$\beta$-stable process killed on leaving $D$. For $0\le f\in C_c^\infty(Q^\circ)$,
define
\[
 u(x)=
 \begin{cases}
 \displaystyle\int_Q G_D^{(\beta)}(x,y)f(y)\,\d y,&x\in D,\\[5pt]
 0,&x\in\R^d\setminus D.
 \end{cases}
\]
Taking $f=f_F$ gives $u=u_F$ from \eqref{eq:reference}. This follows from the Dirichlet representation and uniqueness argument used in the proof below.

\begin{proposition}\label{prop:reference-poisson}
The function $u$ is nonnegative, belongs to $C_b(\R^d)\cap C^\infty(D)$,
and satisfies
\[
 -\L_\beta u=f\quad\text{in }D,\qquad
 u=0\quad\text{on }\R^d\setminus D .
\]
There are constants $c,C>0$, independent of $f$, such that
\begin{align}
 u(x_0)&\ge c\int_Q f(y)\,\d y, \label{eq:poisson-lower}\\
 |(-\L_\alpha) u(x)|&\le C\int_Q\Phi_{d,\delta}(x-y)f(y)\,\d y,
 \qquad x\in Q. \label{eq:mixedpotential}
\end{align}
\end{proposition}
\begin{proof}
The Green representation for a ball gives the unique continuous
pointwise solution of the displayed Dirichlet problem
\cite[Theorem 3.2]{Bucur}. In the proof of that representation, $u$
in $D$ is the difference between the whole-space potential of $f$
and the Poisson integral of its values on $D^c$. The potential is
smooth by transferring derivatives to $f$, and the Poisson integral
is smooth in $D$ \cite[Theorem 2.10 and its proof]{Bucur}. Thus
$u\in C^\infty(D)$, and continuity together with $u=0$ outside the
bounded ball gives $u\in C_b(\R^d)$.

The Green function is positive and continuous off the diagonal
\cite[Theorem 3.1]{Bucur}, so $f\ge0$ gives $u\ge0$. Since the compact
cube $Q$ does not contain $x_0$, we have
\[
 c:=\min_{y\in Q}G_D^{(\beta)}(x_0,y)>0.
\]
We therefore have
$u(x_0)\ge c\int_Q f(y)\,\d y$, which proves \eqref{eq:poisson-lower}.

For \eqref{eq:mixedpotential}, use the cutoff chosen before
Lemma~\ref{lem:correction-second-difference} and write $u=w+H$ as
in \eqref{eq:localize-poisson}. The lemma gives, for $x\in Q$,
\[
 |(-\L_\alpha)H(x)|
 \leq \frac{c_{d,\alpha}}2\int_{\R^d}
       \frac{|H(x+h)+H(x-h)-2H(x)|}{|h|^{d+\alpha}}\,\d h
 \leq CM.
\]

With the same cutoff, let $K_y(z)=\chi(z)\Gamma_\beta(z-y)$
as before Lemma~\ref{lem:localizedRecurrent}. Then
$w(z)=\int_Q K_y(z)f(y)\,\d y$. Lemma~\ref{lem:localizedRecurrent}
for $\beta\geq d$ and Lemma~\ref{lem:localizedPower} for $\beta<d$ give
\[
 \int_{\R^d}\frac{|K_y(x+h)+K_y(x-h)-2K_y(x)|}{|h|^{d+\alpha}}\,\d h
 \leq C\Phi_{d,\delta}(x-y),
 \qquad x,y\in Q,\quad x\ne y .
\]
Set $L_Q=\operatorname{diam}(Q)$. Since
$Q-x\subseteq\overline{B(0,L_Q)}$ for $x\in Q$, we have
\[
 \int_Q\Phi_{d,\delta}(x-y)\,\d y
 \leq |Q|+\begin{cases}
 |\mathbb S^{d-1}|\displaystyle\int_0^{L_Q}r^{\delta-1}\,\d r,
   &\delta<d,\\[5pt]
 2\displaystyle\int_0^{\min\{L_Q,1\}}\log(1/r)\,\d r,
   &\delta=d=1,\\[5pt]
 0,&\delta>d .
 \end{cases}
\]
These integrals are finite. Since $f$ is bounded, the estimate on $K_y$
therefore gives
\begin{align*}
 &\int_Q\int_{\R^d}
 \frac{|K_y(x+h)+K_y(x-h)-2K_y(x)|}{|h|^{d+\alpha}}f(y)\,\d h\,\d y\\
 &\quad\leq C\int_Q\Phi_{d,\delta}(x-y)f(y)\,\d y<\infty .
\end{align*}
Fubini's theorem gives
\[
 (-\L_\alpha)w(x)
 =-\frac{c_{d,\alpha}}2\int_Q
   \left(\int_{\R^d}\frac{K_y(x+h)+K_y(x-h)-2K_y(x)}{|h|^{d+\alpha}}\,\d h\right)
   f(y)\,\d y .
\]
Taking absolute values yields the bound for $w$. Since $\Phi_{d,\delta}\geq1$,
we have $M\leq \int_Q\Phi_{d,\delta}(x-y)f(y)\,\d y$. Adding the bound
for $H$ proves \eqref{eq:mixedpotential}.
\end{proof}

For the sources in Lemma~\ref{lem:referencepotential},
the proposition in particular gives a constant $c_2>0$, independent
of $F$, such that
\begin{equation}\label{eq:referencebelow}
 u_F(x_0)\ge c_2|F|.
\end{equation}
Since $f_F\le\ind_F$, the right side of \eqref{eq:mixedpotential}
is bounded by $C\int_F\Phi_{d,\delta}(x-y)\,\d y$.

\subsection{The probabilistic representation}
The following is a consequence of the martingale problem. This is well known for continuous processes.

\begin{lemma}\label{lem:killed-identity}
Let $D$ be a bounded open set and $x\in D$. Let $X$ be a c\`adl\`ag
Feller process on $\R^d$ started at $x$ and solving the martingale problem
for $\L$.
Assume the kernel satisfies \eqref{eq:integrability} and
$\mathbb E^x\tau_D<\infty$. If $u\in C_b(\R^d)\cap C^\infty(D)$,
$u=0$ on $D^c$, and $\L u$ is bounded in $D$, then
\begin{equation}\label{eq:killed-identity}
 u(x)=\mathbb E^x\int_0^{\tau_D}(-\L u)(X_s)\,\d s .
\end{equation}
\end{lemma}
\begin{proof}
Choose an exhaustion $D_n\Subset D_{n+1}$ of $D$ by open sets. Take
$0\leq\eta_k\leq1$ in $C_c^\infty(D)$ with $\eta_k=1$ on
$\overline{D_k}$, and set $u_k=\eta_k u$. Then
$u_k\in C_c^\infty(\R^d)$ and $u_k\to u$ uniformly because $u$ is
continuous and vanishes on $D^c$.

Fix $n$ with $x\in D_n$. For $k\geq n+1$, the difference $u_k-u$
vanishes on $D_{n+1}$. Thus for $z\in D_n$ only jumps of size at least
$a_n=\dist(\overline{D_n},D_{n+1}^c)>0$ contribute to
$\L(u_k-u)(z)$. By \eqref{eq:integrability},
\[
 \sup_{z\in D_n}|\L(u_k-u)(z)|
 \leq 2\|u_k-u\|_\infty
     \sup_{z\in D_n}\int_{|h|\geq a_n} n(z,h)\,\d h
 \longrightarrow 0.
\]
Since $\tau_{D_n}\leq\tau_D$, the stopped martingale for $u_k$ is
bounded in absolute value by the integrable random variable
$2\|u_k\|_\infty+\tau_{D_n}\sup_{z\in D_n}|\L u_k(z)|$.
Apply optional sampling at $\tau_{D_n}$ to the martingale in
\eqref{eq:martingale} for $u_k$. Uniform convergence of $u_k$ on
$\R^d$ and of $\L u_k$ on $D_n$, together with
$\mathbb E^x\tau_{D_n}<\infty$, gives
\[
 \mathbb E^x u(X_{\tau_{D_n}})-u(x)
 =\mathbb E^x\int_0^{\tau_{D_n}}\L u(X_s)\,\d s .
\]

Set $T=\lim_n\tau_{D_n}\leq\tau_D$. Quasi-left-continuity
\cite[Proposition 22.20]{Kallenberg} gives
$X_{\tau_{D_n}}\to X_T$ almost surely. For each $m$, the exit locations
lie in the closed set $D_m^c$ for all $n\geq m$. Hence
$X_T\in\bigcap_m D_m^c=D^c$, so $T=\tau_D$.
The terminal term converges to zero by bounded convergence because
$u(X_{\tau_D})=0$. The integrals are dominated by
$\tau_D\sup_{z\in D}|\L u(z)|$, which is integrable. Letting
$n\to\infty$ gives \eqref{eq:killed-identity}.
\end{proof}

\section{Construction of the set}\label{sec:sets}
Recall the cube $Q\Subset D\setminus\{x_0\}$ from
Section~\ref{subsec:reference-poisson}. We now construct $F\Subset Q$ of arbitrarily small positive measure.
The mixed-order bound in Proposition~\ref{prop:reference-poisson} reduces
the task to keeping the normalized integral of $\Phi_{d,\delta}$ bounded
uniformly as $|F|$ tends to zero. 

\begin{proposition}\label{prop:sets}
There are finite unions of disjoint closed cubes,
$F_m\Subset Q$, such that $|F_m|\to0$ as $m\rightarrow \infty$ and
\begin{equation}\label{eq:setsbound}
 \sup_m\sup_x\frac1{|F_m|}\int_{F_m}\Phi_{d,\delta}(x-y)\,\d y<\infty.
\end{equation}
\end{proposition}
\begin{proof}[Proof of Proposition~\ref{prop:sets}]
We will use the same construction for the cases $\delta<d$ and $\delta=d$.
Choose a closed axis-parallel cube of side length $L>0$ inside $Q$,
\[
 Q_0=\prod_{i=1}^d[a_i,a_i+L]\Subset Q,
\]
and fix an enlargement radius $r_{\mathrm{grid}}>0$. Write
\[
 Q_0^{(r_{\mathrm{grid}})}
   =\{x\in\R^d:\dist(x,Q_0)<r_{\mathrm{grid}}\}.
\]
For $k=(k_1,\ldots,k_d)\in\{0,\ldots,m-1\}^d$, define the centres
\[
 z_{k,m}=\left(a_i+\frac{L}{m}\left(k_i+\frac12\right)\right)_{i=1}^d.
\]
The grid spacing is $L/m$. We set
\begin{equation}\label{eq:radii}
 r_m=m^{-q},\qquad
 \begin{cases}
 1<q<d/(d-\delta),&\delta<d,\\
 q>1,&\delta=d.
 \end{cases}
\end{equation}
Let $C_{k,m}$ be the closed cube of side length $r_m$ centred at $z_{k,m}$.
Since $q>1$, the cubes are pairwise disjoint and contained in $Q_0$
for all sufficiently large $m$. We choose 
\begin{equation}\label{eq:Fm}
 F_m=\bigcup_{k\in\{0,\ldots,m-1\}^d}C_{k,m},
\end{equation}
so that
\begin{equation}\label{eq:volume}
 |F_m|=m^dr_m^d=m^{-d(q-1)}\longrightarrow0.
\end{equation}
When $x\notin Q_0^{(r_{\mathrm{grid}})}$, $|x-y|\ge r_{\mathrm{grid}}$
for every $y\in F_m$. Otherwise, choose a nearest grid centre
$z_{k_0,m}$ to $x$. If $\dist(x,C_{k_0,m})\le r_m$, then
$C_{k_0,m}\subset\overline{B(x,(1+\sqrt d)r_m)}$ by the triangle inequality.
If $\dist(x,C_{k_0,m})>r_m$, then $|x-y|>r_m$ on that cube.

For the remaining centres, group the indices by $j=\|k-k_0\|_\infty$, the largest
coordinate offset from $k_0$. In the full lattice $\mathbb Z^d$, there
are $(2j+1)^d$ indices with offset at most $j$ and $(2j-1)^d$ with
offset at most $j-1$. For $j\ge1$, the difference satisfies
\[
 (2j+1)^d-(2j-1)^d
 %=d\int_{2j-1}^{2j+1} t^{d-1}\,\d t
 %\le 2d(2j+1)^{d-1}
 \le 2d\,3^{d-1}j^{d-1}.
\]
%The finite grid contains at most that many centres in group $j$. When $d=2$, a complete group lies on the perimeter of a
%square and contains $(2j+1)^2-(2j-1)^2=8j$ centres, as illustrated in
%Figure~\ref{fig:smallsets}.

\begin{figure}[ht]
\centering
\includegraphics[width=\linewidth]{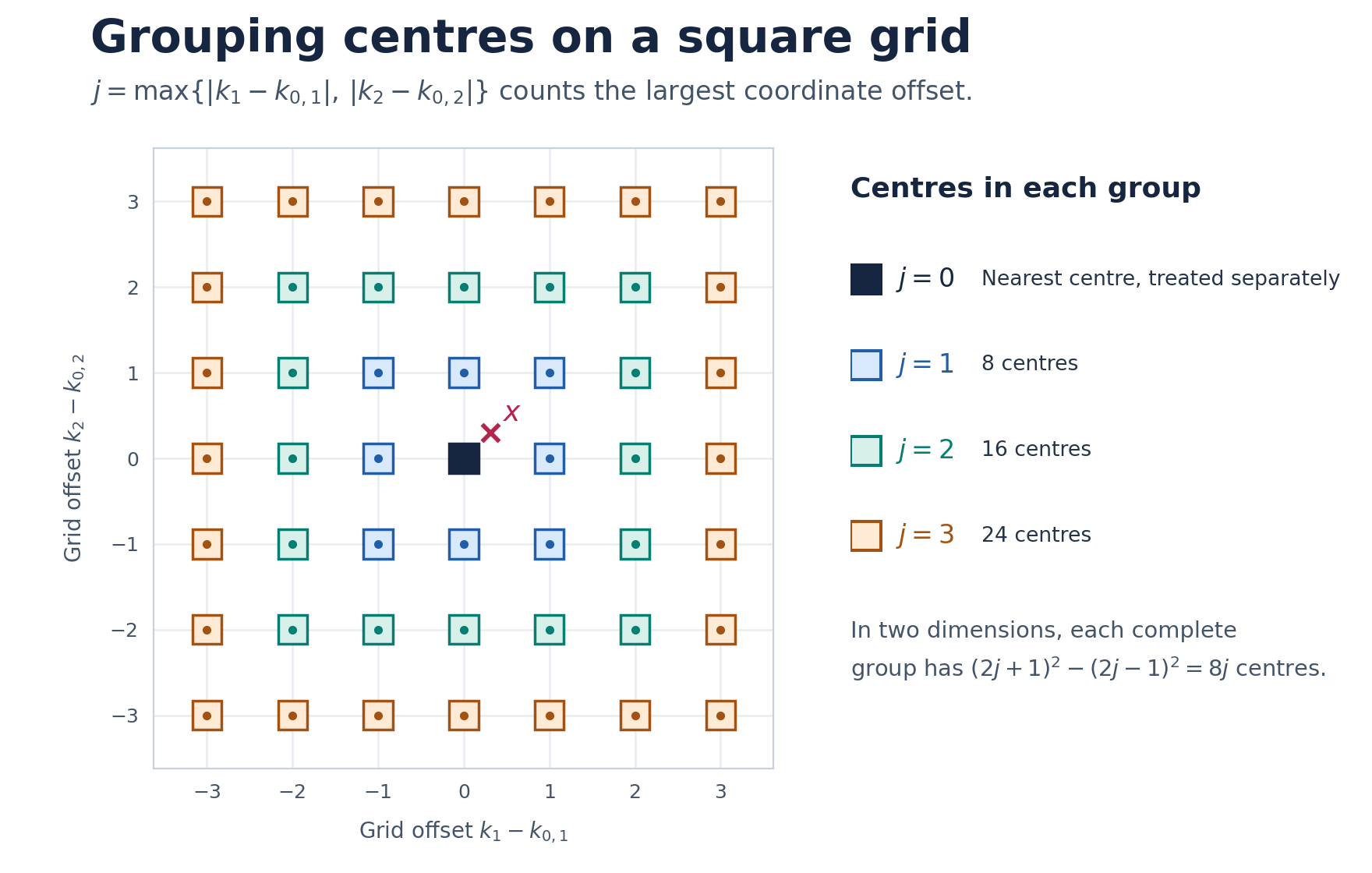}
\caption{Grouping the centres by $j=\|k-k_0\|_\infty$ in dimension two.
The dark square marks the centre indexed by $k_0$, nearest to $x$.
The picture shows three complete groups. Near the edge of the finite
grid a group may contain fewer centres. The grid spacing in physical
coordinates is $L/m$, and the squares are enlarged for visibility.}
\label{fig:smallsets}
\end{figure}

The same index $j$ controls distance. A centre in group $j$ differs
from $z_{k_0,m}$ by $Lj/m$ in at least one coordinate. Since
$z_{k_0,m}$ is nearest to $x$, the triangle inequality gives
$|z_{k,m}-z_{k_0,m}|\le 2|x-z_{k,m}|$. Thus
\[
 |x-z_{k,m}|\geq\frac12|z_{k,m}-z_{k_0,m}|
 \geq\frac{Lj}{2m}
 \qquad\text{when }\|k-k_0\|_\infty=j.
\]
Fix $y\in C_{k,m}$ and write $z=z_{k,m}$ for the centre of its cube.
Each coordinate satisfies $|y_i-z_i|\le r_m/2$, so
\[
 |y-z|^2=\sum_{i=1}^d|y_i-z_i|^2\le \frac{d r_m^2}{4}.
\]
Since $q>1$, for all sufficiently large $m$ we have
$\sqrt d\,r_m/2\le L/(4m)$. Using the bound on $|x-z|$ above and
the triangle inequality $|x-z|\le |x-y|+|y-z|$, we obtain
\[
 |x-y|\ge |x-z|-|y-z|
 \ge \frac{Lj}{2m}-\frac{L}{4m}
 =\frac{L(2j-1)}{4m}\ge \frac{Lj}{4m},\qquad j\ge1.
\]

We first consider the case $0<\delta<d$.  Here $\Phi_{d,\delta}(x-y)=1+|x-y|^{-d+\delta}$, and the constant term
contributes exactly one after division by $|F_m|$. It remains to show
\begin{equation}\label{eq:rieszgrid}
 \sup_m\sup_{x\in\R^d}\frac1{|F_m|}
       \int_{F_m}|x-y|^{-d+\delta}\,\d y<\infty.
\end{equation}
When $x\notin Q_0^{(r_{\mathrm{grid}})}$, the normalized integral is at
most $r_{\mathrm{grid}}^{-d+\delta}$ by the distance bound above.
For $x\in Q_0^{(r_{\mathrm{grid}})}$, splitting at the nearest centre gives
\[
 \int_{F_m}|x-y|^{-d+\delta}\,\d y
 =\int_{C_{k_0,m}}|x-y|^{-d+\delta}\,\d y
  +\sum_{k\ne k_0}\int_{C_{k,m}}|x-y|^{-d+\delta}\,\d y .
\]
If $\dist(x,C_{k_0,m})\le r_m$, the ball bound above gives
\[
 \int_{C_{k_0,m}}|x-y|^{-d+\delta}\,\d y
 \le |\mathbb S^{d-1}|\int_0^{(1+\sqrt d)r_m}s^{\delta-1}\,\d s
 =\frac{|\mathbb S^{d-1}|(1+\sqrt d)^\delta}{\delta}\,r_m^\delta.
\]
If $\dist(x,C_{k_0,m})>r_m$, the same integral is bounded by
$r_m^d r_m^{-d+\delta}=r_m^\delta$. In either case, the nearest cube
contributes at most $Cr_m^\delta$.

The group count and distance bounds give
\begin{align*}
 \sum_{k\ne k_0}\int_{C_{k,m}}|x-y|^{-d+\delta}\,\d y
 &=\sum_{j=1}^{m-1}\sum_{\|k-k_0\|_\infty=j}
       \int_{C_{k,m}}|x-y|^{-d+\delta}\,\d y\\
 &\leq Cr_m^dm^{d-\delta}\sum_{j=1}^{m-1}j^{\delta-1}
 \leq Cr_m^dm^d .
\end{align*}
For the last inequality, on $t\in[j,j+1]$ we have
$j^{\delta-1}\le 2^{(1-\delta)^+}t^{\delta-1}$. Thus
$\sum_{j=1}^{m-1}j^{\delta-1}\le 2^{(1-\delta)^+}\int_1^m t^{\delta-1}\,\d t
\le C_\delta m^\delta$.
Combining the nearest-cube estimate and this sum gives
\[
 \int_{F_m}|x-y|^{-d+\delta}\,\d y
 \leq C\bigl(r_m^\delta+m^dr_m^d\bigr).
\]
After division by $|F_m|=m^dr_m^d$,
\[
 \frac1{|F_m|}\int_{F_m}|x-y|^{-d+\delta}\,\d y
 \leq C\left(1+\frac{r_m^\delta}{m^dr_m^d}\right)
 =C\left(1+m^{q(d-\delta)-d}\right)\leq C,
\]
because $q<d/(d-\delta)$. Dividing the mass into small cubes controls
the contribution of the nearest cube. Their dispersion across the fixed
cube $Q_0$ gives the count and distance estimates that control the
combined contribution of the remaining cubes. This proves
\eqref{eq:rieszgrid}.

We now look at the case $\delta=d$. Since $\delta<2$, this case forces $d=1$ and $\delta=1$. Here
\[
 \Phi_{1,1}(x-y)=1+\log^+\frac1{|x-y|}.
\]
The cubes $C_{k,m}$ of the common grid are now intervals, and
$|F_m|=mr_m$. If $x\notin Q_0^{(r_{\mathrm{grid}})}$, the normalized
integral is bounded by $1+\log^+(1/r_{\mathrm{grid}})$. For
$x\in Q_0^{(r_{\mathrm{grid}})}$, separating the nearest interval gives
\[
 \int_{F_m}\Phi_{1,1}(x-y)\,\d y
 =\int_{C_{k_0,m}}\Phi_{1,1}(x-y)\,\d y
  +\sum_{k\ne k_0}\int_{C_{k,m}}\Phi_{1,1}(x-y)\,\d y .
\]
If $\dist(x,C_{k_0,m})\le r_m$, the interval lies in
$[x-2r_m,x+2r_m]$. For $2r_m\le1$ this gives
\begin{align*}
 \int_{C_{k_0,m}}\Phi_{1,1}(x-y)\,\d y
 &\le 2\int_0^{2r_m}\left(1+\log\frac1s\right)\,\d s\\
 &=4r_m\left(2+\log\frac1{2r_m}\right).
\end{align*}
If $\dist(x,C_{k_0,m})>r_m$, the integral is bounded by
$r_m(1+\log(1/r_m))$. For each $j=1,\ldots,m-1$, the grid bounds above
give at most two centres in group $j$, and $|x-y|\ge Lj/(4m)$ on their
intervals.  Thus, with $C_0=\max\{4/L,1\}$,
\begin{align*}
 \sum_{k\ne k_0}\int_{C_{k,m}}\Phi_{1,1}(x-y)\,\d y
 &=\sum_{j=1}^{m-1}\sum_{|k-k_0|=j}
     \int_{C_{k,m}}\Phi_{1,1}(x-y)\,\d y\\
 &\le 2r_m\sum_{j=1}^{m-1}\left(1+\log^+\frac{C_0m}{j}\right).
\end{align*}
After division by $|F_m|=mr_m$, the nearest interval contributes at most
\[
 C\frac{1+\log(1/r_m)}{m}
 =C\frac{1+q\log m}{m},
\]
which is bounded. For the other intervals, using $j\leq m$ and $C_0\geq1$ gives
\[
 \log^+\frac{C_0m}{j}\leq\log C_0+\log\frac mj.
\]
Moreover,
\[
 \frac1m\sum_{j=1}^m\log\frac mj
 =\frac1m\sum_{j=1}^m\log\frac1{j/m}
 \leq\int_0^1\log\frac1s\,\d s=1,
\]
since $s\mapsto\log(1/s)$ is decreasing. Hence the normalized contribution of all remaining intervals is bounded as well.

Finally, we consider the case $\delta>d$.  Since $\delta<2$, this case forces $d=1$. By definition, $\Phi_{1,\delta}(x-y)=1$. For all sufficiently large $m$, choose a single closed interval
$F_m\Subset Q$ of length $1/m$. Then $|F_m|=1/m\to0$, and for every $x$,
\[
 \frac1{|F_m|}\int_{F_m}\Phi_{1,\delta}(x-y)\,\d y=1.
\]
This completes the proof.
\end{proof}

\section{Krylov counterexample in the discontinuous case}\label{sec:sharp}
We begin with the following lemma which illustrates the main strategy behind our method.

\begin{lemma}\label{lem:occupation}
Let $X$ solve the martingale problem for $\L$, let $D$ be bounded, and let
$u\in C_b(\R^d)\cap C^\infty(D)$ vanish on $D^c$. Assume that the
killed martingale identity \eqref{eq:killed-identity} holds for $u$ and $X$. Suppose that, for $F\Subset D$ of positive measure and $x_0\in D$,
\begin{equation}\label{eq:occupationhyp}
 u(x_0)\geq c_0|F|,\qquad |{-\L u(x)}|\leq C_0|F|\ind_F(x),\quad x\in D.
\end{equation}
If $\mathbb{E}^{x_0}\tau_D<\infty$, then
\begin{equation}\label{eq:occupationconcl}
 \mathbb{E}^{x_0}\int_0^{\tau_D}\ind_F(X_s)\,\d s\geq c_0/C_0.
\end{equation}
\end{lemma}
\begin{proof}
By \eqref{eq:killed-identity} and \eqref{eq:occupationhyp},
\[
 c_0|F|\le u(x_0)
 =\mathbb E^{x_0}\int_0^{\tau_D}(-\L u)(X_s)\,\d s
 \le C_0|F|\mathbb E^{x_0}\int_0^{\tau_D}\ind_F(X_s)\,\d s.
\]
Dividing by $C_0|F|$ proves \eqref{eq:occupationconcl}.
\end{proof}
The following is the main theorem of this section.
\begin{theorem}\label{thm:sharp}
Fix $d\geq1$, $0<\alpha<\beta<2$, a ball $D$, and a point $x_0\in D$.
There are a constant $c_{\mathrm{sharp}}>0$ depending only on
$D,x_0,d,\alpha,\beta$ and finite unions of cubes $F_m\Subset D$
with $|F_m|\to0$ such that, for
\[
 \rho_m=\alpha\ind_{F_m}+\beta\ind_{F_m^c},
\]
every solution of the corresponding martingale problem for which \eqref{eq:killed-identity} holds satisfies
\begin{equation}\label{eq:sharpoccupation}
 \mathbb{E}^{x_0}\int_0^{\tau_D}\ind_{F_m}(X_s)\,\d s\geq c_{\mathrm{sharp}}.
\end{equation}
\end{theorem}

The following elementary estimate supplies the integrability needed in the proof.
\begin{lemma}\label{lem:exit}
Let $0<\alpha\le\beta<2$ and let $X$ solve the martingale problem with
jump kernel
\[
 n(x,h)=c_{d,\rho(x)}|h|^{-d-\rho(x)},\qquad \alpha\le\rho(x)\le\beta.
\]
If $D\subset B_R$, then
\begin{equation}\label{eq:exitbound}
 \sup_{x\in D}\mathbb{E}^x\tau_D\leq C(D,d,\alpha,\beta)<\infty.
\end{equation}
\end{lemma}
\begin{proof}
Choose $\vartheta\in C_c^\infty(\R^d)$ with $0\leq\vartheta\leq1$,
$\vartheta=1$ on $B_R$, and $\vartheta=0$ outside $B_{2R}$.
For $x\in D$, $\vartheta(x+h)+\vartheta(x-h)-2\vartheta(x)\le0$ for every $h$, and
$\vartheta(x+h)+\vartheta(x-h)-2\vartheta(x)=-2$ for $|h|>3R$. Therefore
\begin{align*}
 \L\vartheta(x)
 &=\tfrac12\int_{|h|\le3R}
     \bigl[\vartheta(x+h)+\vartheta(x-h)-2\vartheta(x)\bigr]n(x,h)\,\d h\\
 &\quad-\int_{|h|>3R}n(x,h)\,\d h\\
 &\le-c_{d,\rho(x)}|\mathbb S^{d-1}|\int_{3R}^\infty r^{-1-\rho(x)}\,\d r
 \le -\Lambda_* ,
\end{align*}
where
\[
 \Lambda_*=\min_{q\in[\alpha,\beta]}
 \frac{|\mathbb S^{d-1}|c_{d,q}}{q}(3R)^{-q}>0.
\]
Optional stopping of the defining martingale at $t\wedge\tau_D$ yields
\[
 0\leq\mathbb{E}^x\vartheta(X_{t\wedge\tau_D})
 =1+\mathbb{E}^x\int_0^{t\wedge\tau_D}\L\vartheta(X_s)\,\d s
 \leq1-\Lambda_*\mathbb{E}^x(t\wedge\tau_D).
\]
Thus $\mathbb{E}^x(t\wedge\tau_D)\leq\Lambda_*^{-1}$. Monotone convergence proves \eqref{eq:exitbound}, uniformly over starting points and solutions of the martingale problem.
\end{proof}

\begin{proof}[Proof of Theorem~\ref{thm:sharp}]
Let $F_m\Subset Q$ be the sets of Proposition~\ref{prop:sets}, where
$Q$ is the fixed closed cube in $D\setminus\{x_0\}$ chosen in
Section~\ref{subsec:reference-poisson}. For notational ease, define $u_m=u_{F_m}$ by
\eqref{eq:reference} and $\L_m=\L_{F_m}$ by \eqref{eq:sharporder}.
The lower bound \eqref{eq:referencebelow} gives
\begin{equation}\label{eq:umbelow}
 u_m(x_0)\geq c|F_m|.
\end{equation}
The generator of $u_m$ vanishes on $D\setminus F_m$ by
\eqref{eq:sharpdefect}. For $x\in F_m$, the mixed-order estimate
\eqref{eq:mixedpotential} and $f_{F_m}\le\ind_{F_m}$ give
\[
 |(-\L_m)u_m(x)|
 =|(-\L_\alpha)u_m(x)|
 \le C\int_{F_m}\Phi_{d,\delta}(x-y)\,\d y
 \le C'|F_m|,
\]
where the last inequality is \eqref{eq:setsbound}. Thus
\begin{equation}\label{eq:umdefect}
 |{-\L_mu_m(x)}|\leq C|F_m|\ind_{F_m}(x),\qquad x\in D.
\end{equation}
For any solution under consideration, Lemma~\ref{lem:exit} supplies
integrability of the exit time. By \eqref{eq:umbelow} and \eqref{eq:umdefect},
Lemma~\ref{lem:occupation} gives \eqref{eq:sharpoccupation} with
$c_{\mathrm{sharp}}=c/C$.
The constants $c$ and $C$ are independent of $m$.
\end{proof}

\subsection{The analytic counterpart}
We now use $u_m$ and $\L_m$ to disprove the corresponding maximum
estimate for the discontinuous orders. For $1\leq p<\infty$,
\eqref{eq:umdefect} gives
\[
 \norm{-\L_mu_m}_{L^p(D)}^p
 =\int_{F_m}|(-\L_m)u_m(x)|^p\,\d x
 \leq \int_{F_m}(C|F_m|)^p\,\d x=C^p|F_m|^{p+1},
\]
whereas \eqref{eq:umbelow} gives $\norm{u_m}_{L^\infty(D)}\geq c|F_m|$. Hence, whenever the denominator is nonzero,
\begin{equation}\label{eq:sharpratio}
 \frac{\norm{u_m}_\infty}{\norm{-\L_mu_m}_{L^p(D)}}
 \geq c|F_m|^{-1/p}\longrightarrow\infty.
\end{equation}
The norm inequality below follows directly from the two bounds.
\begin{corollary}\label{cor:sharpanalytic}
For every $1\leq p<\infty$ and $M>0$, there is a finite $m$ such that
\[
 \norm{u_m}_\infty>M\norm{-\L_mu_m}_{L^p(D)}.
\]
\end{corollary}

\section{Krylov counterexample in the continuous case}\label{sec:smooth}
In this section, the stable index $\rho(x)$ depends smoothly on $x$. Our aim is to prove the following theorem.
\begin{theorem}\label{thm:smooth}
Let $D$ be a ball in $\R^d$, fix $x_0\in D$, and let
$1<\alpha<\beta<2$. Let $Q$ be the cube from
Section~\ref{subsec:reference-poisson}. There is a constant
$c_*=c_*(D,x_0,d,\alpha,\beta)>0$ such that, for every $\eta>0$, there are
a smooth function
\[
 \rho\in C^\infty(\R^d),\qquad \alpha\leq\rho\leq\beta,\qquad
 \rho=\beta\quad\text{on }Q^c,
\]
and a finite union of closed cubes $F\Subset Q$, with $0<|F|<\eta$, for
which the process generated by $\L_\rho$ satisfies
\begin{equation}\label{eq:smoothoccupation}
 \mathbb{E}^{x_0}\int_0^{\tau_D}\ind_F(X_s)\,\d s\geq c_*.
\end{equation}
\end{theorem}

\subsection{Smoothing the operator}
Fix $m$, and write $F=F_m\Subset Q$
and $u=u_m$. We suppress the index $m$ in the notation
$\rho_\varepsilon$, $T_\varepsilon$ and $e_\varepsilon$ while $m$ is fixed.
Choose $0<\varepsilon<1/4$ smaller than
$\dist(F,(Q^\circ)^c)$ and sufficiently small relative to the side
lengths and separation of the cubes in $F$. The closed
$\varepsilon$-neighbourhood of $F$ then lies in $Q^\circ$.
Choose $\chi_\varepsilon\in C_c^\infty(Q^\circ)$ such that
\[
 0\leq\chi_\varepsilon\leq1,\qquad \chi_\varepsilon=1\text{ on }F,
 \qquad \chi_\varepsilon=0\text{ if }\dist(x,F)\geq\varepsilon.
\]
Set
\begin{equation}\label{eq:smoothorder}
 \rho_\varepsilon(x)=\beta-(\beta-\alpha)\chi_\varepsilon(x).
\end{equation}
The order is $\alpha$ on $F$ and $\beta$ off $F\cup T_\varepsilon$, where
\[
 T_\varepsilon=\{x:0<\dist(x,F)<\varepsilon\}.
\]
Let $N_m=\#\mathcal C(F_m)$. If
$C=\prod_{i=1}^d[\ell_i,u_i]$ is a cube nearest to $x\in T_\varepsilon$,
then $x\notin C$ and $\dist(x,C)<\varepsilon$. There is a coordinate $i$
for which $x_i<\ell_i$ or $x_i>u_i$. In the first case
$|x_i-\ell_i|<\varepsilon$, and in the second
$|x_i-u_i|<\varepsilon$. Thus at most $2dN_m$ slabs of the form
$\{x:|x_i-a|<\varepsilon\}$ cover $T_\varepsilon$.
If $\ell_C$ denotes the side length of a cube $C$, the closed
$\varepsilon$-neighbourhood $F_\varepsilon=\{x:\dist(x,F)\le\varepsilon\}$
also satisfies
\[
 |T_\varepsilon|\le |F_\varepsilon\setminus F|
 \le\sum_{C\in\mathcal C(F)}\bigl((\ell_C+2\varepsilon)^d-\ell_C^d\bigr).
\]
Indeed, each point of $F_\varepsilon\setminus F$ lies in one of the
coordinate enlargements of a cube and outside that cube. 

By \cite[Theorem 3.1]{KKS}, the martingale problem for $\L_{\rho_\varepsilon}$
is well posed and its solution is a Feller and strong Feller process. The
theorem applies because the index $\rho_\varepsilon$ and the intensity
$|\mathbb S^{d-1}|c_{d,\rho_\varepsilon}$ are Lipschitz. Indeed,
$\rho_\varepsilon$ is smooth and constant outside a compact set, and
$r\mapsto c_{d,r}$ is smooth on $[\alpha,\beta]$. Take the open neighbourhood $Q_1$ of $Q$ defined before
Lemma~\ref{lem:correction-second-difference}. The collars are contained in
$Q^\circ\subset Q_1$, and $Q_1\Subset D$ is fixed independently of
$m$ and $\varepsilon$. The solution $u=u_F$ of \eqref{eq:reference}
is smooth in $D$. Once $F$ is fixed,
\begin{equation}\label{eq:MF}
 M_F:=\sup_{x\in Q_1}\sup_{r\in[\alpha,\beta]}|\L_ru(x)|<\infty.
\end{equation}
To see this, choose $0<a<\min\{1,\dist(Q_1,D^c)/2\}$ and put
$E=\{z:\dist(z,Q_1)\le a\}\Subset D$. For $x\in Q_1$ and $|h|<a$,
\[
 |u(x+h)+u(x-h)-2u(x)|\le |h|^2\sup_{|t|\le1}\|D^2u(x+th)\|
 \le |h|^2\|D^2 u\|_{L^\infty(E)} .
\]
For $|h|\ge a$ use $|u(x+h)+u(x-h)-2u(x)|\le4\|u\|_\infty$. Thus, uniformly
in $x\in Q_1$ and $r\in[\alpha,\beta]$,
\begin{align*}
 |\L_r u(x)|
 &\le\frac{c_{d,r}}2\biggl(
   \int_{|h|<a}\frac{|u(x+h)+u(x-h)-2u(x)|}{|h|^{d+r}}\,\d h\\
 &\qquad+\int_{|h|\ge a}\frac{|u(x+h)+u(x-h)-2u(x)|}{|h|^{d+r}}\,\d h\biggr)\\
 &\le C\left(\|D^2u\|_{L^\infty(E)}\frac{a^{2-r}}{2-r}
            +\|u\|_\infty\frac{a^{-r}}r\right)\\
 &\le C\left(\|D^2u\|_{L^\infty(E)}\frac{a^{2-\beta}}{2-\beta}
            +\|u\|_\infty\frac{a^{-\beta}}\alpha\right)<\infty .
\end{align*}
The right-hand side may depend on $F$ through $u$ which itself depends on $F$.  The sharp and smooth generators agree off $T_\varepsilon$. Set
\begin{equation}\label{eq:decomposition}
 -\L_{\rho_\varepsilon} u=g_F+e_\varepsilon,
 \qquad g_F=-\L_Fu,
 \qquad e_\varepsilon=(\L_F-\L_{\rho_\varepsilon})u.
\end{equation}
Then
\begin{equation}\label{eq:errorbound}
 |g_F|\leq C|F|\ind_F,\qquad |e_\varepsilon|\leq2M_F\ind_{T_\varepsilon}.
\end{equation}
It remains to show that the expected time spent in the collar tends to zero, uniformly over these smooth processes.

\subsection{A thin-slab estimate}
\begin{lemma}\label{lem:slab}
Assume $1<\alpha<\beta<2$. Let $X$ be a stable-like process with smooth stable index $\alpha\leq\rho\leq\beta$, killed on leaving a fixed bounded domain $D$. For each coordinate $i$, each $a$ in a fixed bounded range, and $0<r<1/4$,
\begin{equation}\label{eq:slab}
 \sup_{x\in D}\mathbb{E}^x\int_0^{\tau_D}\ind_{\{|X_s^{(i)}-a|<r\}}\,\d s
 \leq Cr^{\alpha-1}.
\end{equation}
The constant is independent of derivatives and moduli of continuity of $\rho$.
\end{lemma}
\begin{proof}
Choose $R_D$ such that $D\subset B(0,R_D)$, and fix $A$ such that
$|a|\leq A$. Choose
$\chi\in C_c^\infty(\R^d)$ with $0\leq\chi\leq1$, equal to one on
$B(0,R_D+1)$ and supported in $B(0,R_D+2)$. Set
\[
 S_r=\{x:|x_i-a|<r\},\qquad
 \Psi_r(x)=\chi(x)\sqrt{(x_i-a)^2+r^2}.
\]
Then $\Psi_r\in C_c^\infty(\R^d)$ and
\[
 0\leq\Psi_r\leq R_D+2+A+\tfrac14=:M,
\]
uniformly in $i,a,r$ and $\rho$. For $x\in D$, write $q=\rho(x)$. We therefore have
\[
 \L_\rho\Psi_r(x)
 =\frac{c_{d,q}}2\int_{\R^d}
       \frac{\Psi_r(x+h)+\Psi_r(x-h)-2\Psi_r(x)}{|h|^{d+q}}\,\d h.
\]
For fixed $r$, Taylor's formula gives
$|\Psi_r(x+h)+\Psi_r(x-h)-2\Psi_r(x)|\leq \|D^2\Psi_r\|_\infty|h|^2$. Using this
for $|h|\leq1$ and $|\Psi_r(x+h)+\Psi_r(x-h)-2\Psi_r(x)|\leq4M$ for $|h|>1$, we obtain 
\[
 \int_{\R^d}\frac{|\Psi_r(x+h)+\Psi_r(x-h)-2\Psi_r(x)|}{|h|^{d+q}}\,\d h
 \leq |\mathbb S^{d-1}|\left(
 \frac{\|D^2\Psi_r\|_\infty}{2-q}+\frac{4M}{q}\right).
\]
For $|h|\leq1$ the cutoff function is one, so convexity
of $v\mapsto\sqrt{v^2+r^2}$ gives $\Psi_r(x+h)+\Psi_r(x-h)-2\Psi_r(x)\geq0$.

Let $e_i$ be the $i$-th coordinate vector and set $J_r=B(3re_i,r)$.
For $h\in J_r$ we have $h_i>2r$ and $|h|<4r<1$. If $x\in D\cap S_r$
and $v=x_i-a$, then $|v|<r$. Since $h_i>2r$, we have
$|v+h_i|+|v-h_i|=2h_i$. Using $\sqrt{t^2+r^2}\geq |t|$ at the two
shifted points gives
\[
 \Psi_r(x+h)+\Psi_r(x-h)-2\Psi_r(x)
 \geq 2h_i-2\sqrt{v^2+r^2}
 \geq (4-2\sqrt2)r\geq r.
\]
Put $c_{\min}=\min_{q\in[\alpha,\beta]}c_{d,q}>0$. Keeping the integral over
$J_r$ in the small-jump contribution gives, for $x\in D$,
\begin{align*}
 \frac{c_{d,q}}2\int_{|h|\leq1}
       \frac{\Psi_r(x+h)+\Psi_r(x-h)-2\Psi_r(x)}{|h|^{d+q}}\,\d h
 &\geq \ind_{S_r}(x)\frac{c_{\min}}{2}\frac{r\,|B(0,1)|r^d}{(4r)^{d+q}}\\
 &\geq c\,r^{1-\alpha}\ind_{S_r}(x),
\end{align*}
where the last inequality uses $q\in[\alpha,\beta]$ and $r<1$.
For the large jumps, $\Psi_r(x+h)+\Psi_r(x-h)-2\Psi_r(x)\geq-2M$ since
$0\leq\Psi_r\leq M$. Thus
\begin{align*}
 &\frac{c_{d,q}}2\int_{|h|>1}
       \frac{\Psi_r(x+h)+\Psi_r(x-h)-2\Psi_r(x)}{|h|^{d+q}}\,\d h\\
 &\quad\geq -c_{d,q}M|\mathbb S^{d-1}|\int_1^\infty t^{-1-q}\,\d t\\
 &\quad=-\frac{c_{d,q}M|\mathbb S^{d-1}|}{q}\geq -C.
\end{align*}
Combining these estimates yields
\begin{equation}\label{eq:slabgenerator}
 \L_\rho\Psi_r(x)\geq c\,r^{1-\alpha}\ind_{S_r}(x)-C,
 \qquad x\in D.
\end{equation}

Using the following
\[
 \mathbb E^x\Psi_r(X_{t\wedge\tau_D})-\Psi_r(x)
 =\mathbb E^x\int_0^{t\wedge\tau_D}\L_\rho\Psi_r(X_s)\,\d s 
\]
together with $0\leq\Psi_r\leq M$, \eqref{eq:slabgenerator} give
\[
 c\,r^{1-\alpha}\mathbb E^x\int_0^{t\wedge\tau_D}\ind_{S_r}(X_s)\,\d s
 \leq M+C\mathbb E^x(t\wedge\tau_D).
\]
By Lemma~\ref{lem:exit}, the right-hand side is bounded independently
of $x,t,i,a,r$ and $\rho$. Letting $t\to\infty$ by monotone convergence
and dividing by $c\,r^{1-\alpha}$ proves \eqref{eq:slab}.
\end{proof}

\subsection{Proof of the smooth occupation theorem}
\begin{proof}[Proof of Theorem~\ref{thm:smooth}]
Let $S_1,\ldots,S_J$ be the covering slabs constructed above, so that
$J\le2dN_m$ and $\ind_{T_\varepsilon}\le\sum_{j=1}^J\ind_{S_j}$.
By Lemma~\ref{lem:slab},
\begin{equation}\label{eq:collartime}
 \mathbb E^{x_0}\int_0^{\tau_D}\ind_{T_\varepsilon}(X_s)\,\d s
 \le \sum_{j=1}^{J}\mathbb E^{x_0}\int_0^{\tau_D}\ind_{S_j}(X_s)\,\d s
 \le C N_m\varepsilon^{\alpha-1}.
\end{equation}
We apply \eqref{eq:killed-identity} to $u=u_m$ and the Feller process
with generator $\L_{\rho_\varepsilon}$. The reference potential is
smooth in $D$, bounded and continuous on $\R^d$, and zero on $D^c$.
Its generator is bounded by \eqref{eq:errorbound}, and
Lemma~\ref{lem:exit} makes the exit time integrable. It follows that
\begin{align}
 u(x_0)&=\mathbb{E}^{x_0}\int_0^{\tau_D}(-\L_{\rho_\varepsilon} u)(X_s)\,\d s\notag\\
 &\leq C|F|\mathbb{E}^{x_0}\int_0^{\tau_D}\ind_F(X_s)\,\d s
 +2M_F\mathbb{E}^{x_0}\int_0^{\tau_D}\ind_{T_\varepsilon}(X_s)\,\d s.
 \label{eq:smoothdynkin}
\end{align}
To track the constants, take $c_{\mathrm{low}}=c_2$ from
\eqref{eq:referencebelow}. It is uniform in $m$.
For $F=F_m$, the calculation preceding \eqref{eq:umdefect} gives
$|g_F|\le C_{\mathrm{mix}}|F_m|\ind_{F_m}$ with a single
$C_{\mathrm{mix}}$ for the whole sequence. Thus \eqref{eq:smoothdynkin} and
\eqref{eq:collartime} give
\begin{equation}\label{eq:almostoccupation}
 \begin{aligned}
 c_{\mathrm{low}}|F_m|
 &\leq C_{\mathrm{mix}}|F_m|
       \mathbb E^{x_0}\int_0^{\tau_D}\ind_{F_m}(X_s)\,\d s\\
 &\quad+C_{\mathrm{slab}}M_{F_m}N_m\varepsilon^{\alpha-1},
 \end{aligned}
\end{equation}
where $C_{\mathrm{slab}}$ includes the slab covering constant and the
factor $2$ in \eqref{eq:smoothdynkin}. It too is independent of $m$
and $\varepsilon$. The quantities $M_{F_m}$ and $N_m$ may grow with $m$.

Given $\eta>0$, choose $m$ so that $0<|F_m|<\eta$ and fix it. Since
$M_{F_m}$ and $N_m$ are finite and $\alpha-1>0$, we can choose
$\varepsilon=\varepsilon(m)$ small enough so that 
\[
 C_{\mathrm{slab}}M_{F_m}N_m\varepsilon(m)^{\alpha-1}
 \leq \tfrac12 c_{\mathrm{low}}|F_m|.
\]
We now apply this to \eqref{eq:almostoccupation} and divide by
$C_{\mathrm{mix}}|F_m|$ to see that the expected occupation of $F_m$ is at least
$c_*=c_{\mathrm{low}}/(2C_{\mathrm{mix}})>0$. 
\end{proof}
\begin{remark}
Suppose \eqref{eq:krylov} held with a constant $C$ uniform over smooth
$\rho$ with $\alpha\le\rho\le\beta$. Given $\eta>0$,
Theorem~\ref{thm:smooth} supplies such a $\rho$ and a set $F$ with
$0<|F|<\eta$. Testing with $f=\ind_F$ gives
$c_*\le C|F|^{1/p}\le C\eta^{1/p}$, contradicting $c_*>0$ as
$\eta\downarrow0$. The occupation lower bound is for the process
with smooth index $\rho_\varepsilon$. The discontinuous generator $\L_F$
is used only in the deterministic estimate of $g_F$.
\end{remark}

\section{Proof of the main result}\label{sec:mainproof}
We begin with the following proposition.

\begin{proposition}\label{prop:killed-continuity}
Let $D=B(x_D,R)$, let $\rho\in C^\infty(\R^d)$ satisfy
$0<\alpha\leq \rho\leq\beta<2$. Assume that $\rho$ is constant outside
a compact set and that $\rho=\beta$ in an interior neighbourhood of
$\partial D$. Let $X$ be the associated stable-like process.
For any bounded Borel function $f:D\to\R$, define
\begin{equation}\label{eq:killed-potential}
 v(x)=\mathbb{E}^x\int_0^{\tau_D}f(X_s)\,\d s\quad (x\in D),
 \qquad v=0\quad\hbox{on }D^c.
\end{equation}
Then $v\in C_b(\R^d)$. Moreover, there exist $\varepsilon>0$ and
$C<\infty$, independent of $f$, such that
\[
 |v(x)|\leq C\norm f_\infty\dist(x,\partial D)^{\beta/2}
 \qquad\text{for }x\in D,\quad \dist(x,\partial D)<\varepsilon.
\]
\end{proposition}

\begin{proof}
By Lemma~\ref{lem:exit},
\[
 C_0:=\sup_{x\in D}\mathbb E^x\tau_D<\infty,
 \qquad
 |v(x)|\le \norm f_\infty\,\mathbb E^x\tau_D\quad (x\in D).
\]

We first prove continuity in $D$. The process $X$ is Feller and strong Feller by
\cite[Theorem 3.1]{KKS}. Applying \cite[Theorem 1.4]{CK} with the
multiplicative functional identically equal to one gives the strong Feller
property of the killed semigroup
\[
 P_t^D g(x)=\mathbb E^x[g(X_t)\ind_{\{t<\tau_D\}}],\qquad x\in D.
\]
Thus $P_t^D g$ is continuous in $D$ for every bounded Borel $g$ and every $t>0$.
For $t>0$, set $\sigma_t=t\wedge\tau_D$. Splitting the occupation integral
at $t$ and applying the Markov property on $\{t<\tau_D\}$ gives
\begin{equation}\label{eq:dpp}
 v(x)=\mathbb E^x\left[\int_0^{\sigma_t}f(X_s)\,\d s
                         +v(X_{\sigma_t})\right].
\end{equation}
The right-hand side equals $\int_0^t P_s^D f(x)\,\d s+P_t^D v(x)$,
since $v=0$ on $D^c$. Hence
\[
 \sup_{x\in D}|v(x)-P_t^D v(x)|
 \le \sup_{x\in D}\int_0^t |P_s^D f(x)|\,\d s
 \le t\norm f_\infty.
\]
Since $v$ is bounded, $P_t^D v$ is continuous in $D$ for each $t>0$.
The uniform convergence as $t\downarrow0$ proves continuity of $v$ in $D$.

We next prove the boundary estimate.  Choose $a\in(0,R)$ sufficiently small that $\rho=\beta$ on the collar
\[
 U=\{x\in D:\dist(x,\partial D)<a\},
 \qquad K=\overline{B(x_D,R-a)}=D\setminus U.
\]
Let $\theta=\tau_U$ and use Getoor's ball function \cite{Getoor}
\[
 b(x)=C_{d,\beta}(R^2-|x-x_D|^2)_+^{\beta/2}.
\]
With the normalization in \cite[(1.4)]{RSDirichlet}, it satisfies
$-\L_\beta b=1$ in $D$ and $b=0$ on $D^c$. Since $\rho=\beta$ on $U$,
we have $-\L_\rho b=1$ on $U$.

Exhaust $U$ by open sets $U_n\Subset U_{n+1}$, and approximate $b$ by
$\eta_k b$ using the cutoffs in the proof of Lemma~\ref{lem:killed-identity}
for the domain $D$. The approximants converge uniformly to $b$, and their
generators converge uniformly on each $U_n$ by the same tail estimate.
Apply optional sampling at $\tau_{U_n}\leq\tau_D$. After taking
$k\to\infty$, let $n\to\infty$. Quasi-left-continuity gives
$\tau_{U_n}\uparrow\theta$ and $X_{\tau_{U_n}}\to X_\theta$, while
$\mathbb E^x\tau_D<\infty$ gives convergence of the time integrals.
Since $-\L_\rho b=1$ on $U$, this yields
\[
 b(x)=\mathbb E^x[\theta+b(X_\theta)],\qquad x\in U.
\]

Write $w(x)=\mathbb E^x\tau_D$ on $D$ and set $w=0$ on $D^c$.
The strong Markov property at $\theta$ gives
$w(x)=\mathbb E^x[\theta+w(X_\theta)]$ for $x\in U$.
Since $b$ is positive on the compact set $K$, we have $w\leq Ab$ on
$U^c=K\cup D^c$ for $A=\max\{1,C_0/\min_K b\}$.
As $X_\theta\in U^c$ and $A\geq1$, it follows that
\[
 w(x)\leq A\,\mathbb E^x[\theta+b(X_\theta)]=Ab(x),
 \qquad x\in U.
\]
Finally, for $x\in U$,
\[
 R^2-|x-x_D|^2
 =(R+|x-x_D|)\dist(x,\partial D)
 \le 2R\dist(x,\partial D).
\]
Combining this with $|v(x)|\le \norm f_\infty\,\mathbb E^x\tau_D$ proves
the boundary estimate with $\varepsilon=a$ and $C$ independent of $f$.
In particular, $v(x)\to0$ as $x$ approaches $\partial D$ from within $D$,
so the extension by zero belongs to $C_b(\R^d)$.
\end{proof}

\begin{definition}\label{def:viscosity}
Let $f\in C_b(D)$. A bounded continuous function $u$ on $\R^d$ with
$u=0$ on $D^c$ is a viscosity subsolution of $-\L_\rho u=f$ in $D$ if
the following holds. For every $x\in D$, every $B(x,r)\Subset D$, and
every $\varphi\in C^2(B(x,r))$ such that $\varphi(x)=u(x)$ and
$\varphi\geq u$ on $B(x,r)$, we have, for every $0<a<r$,
\begin{equation}\label{eq:splitviscosity}
\begin{aligned}
 &-\tfrac12\int_{|h|<a}\bigl[\varphi(x+h)+\varphi(x-h)-2\varphi(x)\bigr]n(x,h)\,\d h\\
 &\quad-\tfrac12\int_{|h|\geq a}\bigl[u(x+h)+u(x-h)-2u(x)\bigr]n(x,h)\,\d h
 \leq f(x).
\end{aligned}
\end{equation}
A bounded continuous function $u$ with $u=0$ on $D^c$ is a viscosity
supersolution of $-\L_\rho u=f$ if, for every $x\in D$,
$B(x,r)\Subset D$, and $\varphi\in C^2(B(x,r))$ with $\varphi(x)=u(x)$
and $\varphi\le u$ on $B(x,r)$, the inequality in
\eqref{eq:splitviscosity} holds in the reverse direction for every $0<a<r$.
A viscosity solution is both a subsolution and a supersolution.
\end{definition}

This definition is adapted from \cite[Definition 2]{BI}.
The small jumps use the smooth test, and the large jumps use the values
of $u$ itself, including its values on $D^c$.

For stable-like operators with a fixed order, Arapostathis, Biswas and
Caffarelli~\cite[Theorem 3.2]{ABC} identify the occupation potential
\eqref{eq:killed-potential} with the classical Dirichlet solution under their
regularity assumptions. For our variable-order kernel, we use the stopped
martingale identity to identify the potential as a viscosity solution.

\begin{proposition}\label{prop:killed-viscosity}
Under the hypotheses of Proposition~\ref{prop:killed-continuity}, take
$f\in C_b(D)$ and let $v$ be given by \eqref{eq:killed-potential}.
Then $v$ is a viscosity solution of $-\L_\rho v=f$ in $D$ with
$v=0$ on $D^c$  in the sense of Definition~\ref{def:viscosity}.
\end{proposition}

\begin{proof}
By Proposition~\ref{prop:killed-continuity}, $v\in C_b(\R^d)$ and
$v=0$ on $D^c$. Fix $x\in D$, put $\sigma_t=t\wedge\tau_D$, and let
$\varphi\in C^2(\R^d)$ be bounded with $\varphi\geq v$ on $\R^d$ and
$\varphi(x)=v(x)$.

Take $0\leq\eta_k\leq1$ in $C_c^\infty(\R^d)$ equal to one on $B(0,k)$.
Let $\zeta_k$ be a nonnegative smooth mollifier of integral one supported
in $B(0,1/k)$. Set $\varphi_k=(\eta_k\varphi)*\zeta_k$. Then
$\varphi_k\in C_c^\infty(\R^d)$, $\|\varphi_k\|_\infty\leq\|\varphi\|_\infty$,
and $\varphi_k\to\varphi$ in $C^2$ on compact sets. Optional sampling in
\eqref{eq:martingale} gives
\[
 \mathbb E^x[\varphi_k(X_{\sigma_t})]-\varphi_k(x)
 =\mathbb E^x\int_0^{\sigma_t}\L_\rho\varphi_k(X_s)\,\d s .
\]
Put $K=\{y:\dist(y,\overline D)\leq2\}$ and
$M_\varphi=\sup_K\|D^2\varphi\|$. For $k$ large enough that $K\subset B(0,k)$,
the Hessian of $\varphi_k$ is bounded by $M_\varphi$ within distance one of $D$.
For $z\in D$, Taylor's formula and \eqref{eq:structuralbounds} give
\[
 \frac12\big|\varphi_k(z+h)+\varphi_k(z-h)-2\varphi_k(z)\big|n(z,h)
 \leq
 \begin{cases}
 \dfrac{c_+M_\varphi}{2}|h|^{2-d-\beta},&0<|h|\leq1,\\[3pt]
 2c_+\|\varphi\|_\infty |h|^{-d-\alpha},&|h|>1 .
 \end{cases}
\]
The integral of the majorant is
\[
 \frac{c_+|\mathbb S^{d-1}|}{2}
 \left(\frac{M_\varphi}{2-\beta}+\frac{4\|\varphi\|_\infty}{\alpha}\right).
\]
Hence $\L_\rho\varphi_k(z)\to\L_\rho\varphi(z)$ for each $z\in D$, with
a bound uniform in $k$ and $z$. Since $X_s\in D$ for $s<\sigma_t\leq t$,
dominated convergence gives
\[
 \mathbb E^x[\varphi(X_{\sigma_t})]-\varphi(x)
 =\mathbb E^x\int_0^{\sigma_t}\L_\rho\varphi(X_s)\,\d s .
\]
The same majorant applies to $\varphi$. For each $h\ne0$ the
integrand is continuous in $z$, so dominated convergence also gives
$\L_\rho\varphi\in C_b(D)$.

Subtracting the stopped occupation identity \eqref{eq:dpp} from the last
identity and using $\varphi(x)=v(x)$ gives
\[
 0\leq\mathbb E^x\big[\varphi(X_{\sigma_t})-v(X_{\sigma_t})\big]
 =\mathbb E^x\int_0^{\sigma_t}(f+\L_\rho\varphi)(X_s)\,\d s .
\]
As $x\in D$ and the paths are right-continuous, $\sigma_t=t$ for all
sufficiently small $t$ almost surely. Dividing by $t$ and letting
$t\downarrow0$, bounded convergence gives
$-\L_\rho\varphi(x)\leq f(x)$. A global test from below gives the
reverse inequality by the same argument.

Now let $\varphi\in C^2(B(x,r))$ satisfy $\varphi(x)=v(x)$ and
$\varphi\ge v$ on $B(x,r)$, and let $0<a<r$. Choose $a_j\downarrow a$
with $a_j<r$, and $\xi_j\in C_c^\infty(B(x,a_j))$ with $0\le\xi_j\le1$
and $\xi_j=1$ on $B(x,a)$. Since $v$ is continuous with compact support,
mollification gives bounded $v_j\in C^\infty(\R^d)$ with
$v\le v_j\le v+1/j$. Then $\varphi_j=\xi_j\varphi+(1-\xi_j)v_j$, with
$\xi_j\varphi$ extended by zero, is bounded and $C^2$, satisfies
$\varphi_j\ge v$ on $\R^d$ and $\varphi_j(x)=v(x)$, and equals $\varphi$
on $B(x,a)$. Hence $-\L_\rho\varphi_j(x)\le f(x)$. The part of the
integral over $|h|<a$ is that of $\varphi$. For $|h|>a$ we have
$\varphi_j(x\pm h)\to v(x\pm h)$, the $\varphi_j$ are uniformly bounded,
and $\int_{|h|\ge a}n(x,h)\,\d h<\infty$. Dominated convergence gives
\eqref{eq:splitviscosity}. Tests from below are treated in the same way.
\end{proof}

\begin{proof}[Proof of Theorem~\ref{thm:main}]
Fix $p,M,\eta$ and choose the set $F$, the smooth function $\rho$, and
process $X$ from Theorem~\ref{thm:smooth}, with $F\Subset Q$ where $Q$ is from Section~\ref{subsec:reference-poisson},
so that
\[
 |F|<\eta,\qquad M|F|^{1/p}<c_*/2,\qquad
 \mathbb E^{x_0}\int_0^{\tau_D}\ind_F(X_s)\,\d s\geq c_*.
\]
For a cube
$C=\prod_{i=1}^d[\ell_i,u_i]$ in $F$ and $0<\ell<1/4$ less than half the
side length of every cube, set
$C^-=\prod_{i=1}^d[\ell_i+\ell,u_i-\ell]$. Let $F^-$ be the union of
these smaller cubes, so $F^-\Subset F^\circ$. The region $C\setminus C^-$
lies in the $2d$ slabs $|x_i-\ell_i|<\ell$ or $|x_i-u_i|<\ell$.
Let $S_1,\ldots,S_J$ be these slabs over all $N$ cubes, so $J\le2dN$.
By Lemma~\ref{lem:slab},
\[
 \mathbb E^{x_0}\int_0^{\tau_D}\ind_{F\setminus F^-}(X_s)\,\d s
 \le\sum_{j=1}^J\mathbb E^{x_0}\int_0^{\tau_D}\ind_{S_j}(X_s)\,\d s
 \le 2dNC\ell^{\alpha-1}.
\]
Choose $\ell$ sufficiently small that
\begin{equation}\label{eq:shrinking}
 \mathbb E^{x_0}\int_0^{\tau_D}\ind_{F\setminus F^-}(X_s)\,\d s\leq c_*/2.
\end{equation}
Choose
\begin{equation}\label{eq:smoothforcing}
 0\leq f\in C_c^\infty(F^\circ),\qquad f\leq1,\qquad f=1\text{ on }F^-.
\end{equation}
Because $f\geq\ind_{F^-}=\ind_F-\ind_{F\setminus F^-}$, we have
\begin{equation}\label{eq:forcingoccupation}
\begin{aligned}
 \mathbb E^{x_0}\int_0^{\tau_D}f(X_s)\,\d s
 &\ge \mathbb E^{x_0}\int_0^{\tau_D}\ind_F(X_s)\,\d s\\
 &\quad-\mathbb E^{x_0}\int_0^{\tau_D}\ind_{F\setminus F^-}(X_s)\,\d s
 \ge c_*/2 .
\end{aligned}
\end{equation}

Define $v$ by \eqref{eq:killed-potential}. From Theorem~\ref{thm:smooth} we have 
$\rho=\beta$ on $Q^c$, and $Q\Subset D$. From 
Proposition~\ref{prop:killed-continuity},  $v\in C_b(\R^d)$. Using Proposition~\ref{prop:killed-viscosity} we see that $v$ verifies \eqref{eq:mainpde}.
Since $f\geq0$, we have $v\geq0$. Also $|\supp f|\leq|F|<\eta$ and
$\norm f_{L^p(D)}\leq |F|^{1/p}$. Using \eqref{eq:forcingoccupation} we obtain
\[
 \norm v_\infty\geq v(x_0)\geq c_*/2
 > M|F|^{1/p}\geq M\norm f_{L^p(D)},
\]
which finishes the proof.
\end{proof}

\subsection{Full-range analytic extension}
We have the following extension.
\begin{corollary}\label{cor:fullrange}
Let $D$ and $x_0$ be as in Theorem~\ref{thm:main} and allow
$0<\alpha<\beta<2$. There is a constant $c_0=c_0(D,x_0,d,\alpha,\beta)>0$
such that, for every $1\leq p<\infty$, $M>0$, and $\eta>0$, there are a
smooth function $\rho$ taking values in $[\alpha,\beta]$, a function
$f\in C_c^\infty(D)$ with $f\geq0$, and a nonnegative $v\in C_b(\R^d)$
solving $-\L_\rho v=f$ in $D$ in the viscosity sense, with $v=0$ on
$D^c$, such that
\[
 v(x_0)\geq c_0,\qquad |\supp f|<\eta,
 \qquad \|v\|_\infty>M\|f\|_{L^p(D)}.
\]
\end{corollary}
\begin{proof}
Fix $p,M,\eta$. Take $F_m$ from Proposition~\ref{prop:sets} and put
$w=u_{F_m}/|F_m|$, so $w(x_0)\ge c_0>0$ by \eqref{eq:referencebelow}.
For the order $\rho_\varepsilon$ in \eqref{eq:smoothorder}, set
$g=-\L_{\rho_\varepsilon}w$. The pointwise bounds
\eqref{eq:decomposition}--\eqref{eq:errorbound} give
\[
 |g|\le C\ind_{F_m}+b_m\ind_{T_\varepsilon},
 \qquad b_m=2M_{F_m}/|F_m|,
\]
with $C$ independent of $m$ and $\varepsilon$. These bounds hold for
$0<\alpha<\beta<2$.

Choose $m$ so that $2|F_m|<\eta$ and
$MC(2|F_m|)^{1/p}<c_0/2$. For this $m$, let $F_\varepsilon$ be the
closed $\varepsilon$-neighbourhood of $F_m$ and put
$K_\varepsilon=F_\varepsilon\setminus F_m^\circ$.
Then $T_\varepsilon\subset K_\varepsilon$ and $|K_\varepsilon|\to0$
as $\varepsilon\downarrow0$, since $F_m$ is a finite union of cubes
and $|\partial F_m|=0$. For sufficiently small $\varepsilon$, outer
regularity gives open sets $O\Subset Q^\circ$ and $U\Subset O$
containing $F_\varepsilon$ and $K_\varepsilon$, respectively, with
$|O|<2|F_m|$ and $Mb_m|U|^{1/p}<c_0/2$.
Choose $0\le\psi\le1$ in $C_c^\infty(U)$ with $\psi=1$ on
$K_\varepsilon$. With $\chi_\varepsilon$ from \eqref{eq:smoothorder},
set $f=C\chi_\varepsilon+b_m\psi$. Then
$f\in C_c^\infty(O)$, $f\ge |g|$, and
\[
 |\supp f|\le |O|<\eta,\qquad
 M\|f\|_{L^p(D)}\le MC|O|^{1/p}+Mb_m|U|^{1/p}<c_0.
\]

Use the Feller process for $\L_{\rho_\varepsilon}$ constructed in
Section~\ref{sec:smooth} and define $v$ by \eqref{eq:killed-potential}.
Since $\rho_\varepsilon=\beta$ on $Q^c$, Propositions~\ref{prop:killed-continuity}
and~\ref{prop:killed-viscosity} give the claimed continuity and viscosity
equation. Also $v\ge0$. The reference potential $w$ is bounded and
continuous on $\R^d$, smooth in $D$, and zero on $D^c$. Its generator
is bounded by the pointwise estimate above, and Lemma~\ref{lem:exit}
gives integrability of $\tau_D$. Thus \eqref{eq:killed-identity} gives
\[
 c_0\le w(x_0)=\mathbb E^{x_0}\int_0^{\tau_D} g(X_s)\,\d s
 \le v(x_0)\le\|v\|_\infty.
\]
\end{proof}

\end{document}